\documentclass[12pt,a4paper]{amsart}

\usepackage[T1]{fontenc}
\usepackage{lmodern}
\usepackage{amsmath,amssymb,amsthm}
\usepackage{mathtools}
\usepackage{geometry}
\usepackage{cite}
\usepackage
{hyperref}
\usepackage{orcidlink}
\usepackage{enumitem}
\usepackage{color}
\usepackage{microtype}
\usepackage{setspace}

\numberwithin{equation}{section}
\theoremstyle{plain}
\newtheorem{theorem}{Theorem}[section]
\newtheorem{lemma}[theorem]{Lemma}
\newtheorem{proposition}[theorem]{Proposition}
\newtheorem{corollary}[theorem]{Corollary}
\theoremstyle{definition}
\newtheorem{definition}[theorem]{Definition}
\newtheorem{example}[theorem]{Example}
\theoremstyle{remark}
\newtheorem{remark}[theorem]{Remark}

\DeclareMathOperator{\Jac}{Jac}
\begin{document}

\title{On $S$-sdfa-Primary Submodules over Commutative Rings}

\author{Birgit Richter \orcidlink{0000-0003-3407-6030}
}
\address{Fachbereich Mathematik der Universit\"at Hamburg,
  Bundesstra{\ss}e 55, 20146 Hamburg,  Germany}
\email{birgit.richter@uni-hamburg.de}

\author{G\"ursel Ye\c{s}ilot \orcidlink{0000-0002-7279-9275}
}
\address{Department of Mathematics, Yildiz Technical University, Istanbul, Turkey}
\email{gyesilot@yildiz.edu.tr}
\date{\today}

\begin{abstract}
Let $R$ be a commutative ring with identity, $M$ a unital $R$-module, and
$S \subset R$ a multiplicatively closed subset with $0 \notin S$ and $1 \in S$. 
We call a proper submodule $N$ of $M$ with $(N :_R M) \cap S = \emptyset$ 
\emph{$S$-sdfa-primary}, if there exists a uniform element $s \in S$ such that
$(a^2 - b^2)m \in N$ implies $s(a-b)m \in N$ or $s(a+b)^k m \in N$ for some
positive integer $k$, for all $a, b \in R$ and $m \in M$. 

We develop the 
foundational theory of this notion, including basic properties, equivalent
characterizations, and a product structure theorem for products in which exactly
one factor satisfies the disjointness condition. We establish its
behavior under localization (for finitely generated modules) and, for the amalgamated algebra along a ring homomorphism which yields the amalgamated duplication as a special case. We also study how the $S$-sdfa-primary condition interacts
with the idealization construction.  
\end{abstract}

\maketitle

\section{Introduction}

Throughout this paper we assume that all rings are commutative with identity
$1 \neq 0$ 
and that every module is unital. We fix a ring $R$ and an $R$-module $M$.
As usual, $U(R)$ denotes the group of units and $\Jac(R)$ is the Jacobson
radical of $R$. For a submodule $N$ of $M$ we write $(N :_R M) =
\{r \in R : rM \subseteq N\}$ for the colon ideal of $N$ in $M$. We also use the notation 
$(N :_R m) := \{r \in R : rm \in N\}$ for $m \in M$ and $(N :_M s)
:= \{x \in M : sx \in N\}$ for $s \in R$.  
Every multiplicatively closed subset $S \subset R$ is assumed to satisfy
$0 \notin S$ and $1 \in S$. 

The study of prime and primary submodules plays a central role in
commutative algebra. A proper submodule $N$ of $M$ is \emph{prime} if $rm \in N$
implies $r \in (N :_R M)$ or $m \in N$~\cite{Lu1984, McCaslandMoore1992},
and \emph{primary} if $rm \in N$ implies $r^k M \subseteq N$ for some $k \geq 1$
or $m \in N$~\cite{Smith2001}. Over the past two decades these notions have generalized in many different ways, including $n$-absorbing
submodules~\cite{DaraniSoheilnia2011, DaraniSoheilnia2012}, weakly prime
submodules~\cite{EbrahimiAtani2007}, weakly primary
ideals~\cite{EbrahimiAtani2005},
$2$-absorbing primary submodules~\cite{Mostafanasab2016}, $S$-prime and
$S$-primary submodules~\cite{Sevim2019, AnsariToroghy2022, Mirzaei2026}
(building on the $S$-prime ideals of~\cite{HamedMalek2020}), and, dually,
$S$-secondary submodules~\cite{Farshadifar2021}.

The $S$-primary notion, developed systematically by Ansari-Toroghy and
Pourmortazavi~\cite{AnsariToroghy2022}, weakens the primary conclusion by
requiring only that $sm \in N$ or $sr \in \sqrt{(N :_R M)}$, the radical of
$(N :_R M)$,  for a fixed $s \in S$.
A key feature of their theory is a colon-stabilization lemma asserting
that for every $S$-primary submodule $N$ there exists an $s \in S$ with
$(N :_M s') \subseteq (N :_M s)$ for every $s' \in S$, which underpins their
localization results. A parallel development in ideal theory led Anderson,
Badawi, and Coykendall~\cite{AndersonBadawi2024} to introduce
\emph{square-difference factor absorbing} ideals, and subsequently Khashan,
Yetkin \c{C}elikel, and Tekir~\cite{KhashanCelikelTekir2025} introduced the
\emph{sdfa-primary} ideal concept: a proper ideal $I$ is sdfa-primary if
$a^2 - b^2 \in I$ implies $a - b \in I$ or $a + b \in \sqrt{I}$. This condition
exploits the asymmetric factorization $a^2 - b^2 = (a-b)(a+b)$ and captures
arithmetic structure beyond the reach of classical primary conditions.

\bigskip

The present paper combines these two lines of research by introducing and
developing the theory of \emph{$S$-sdfa-primary submodules}. Lifting the
sdfa-primary ideal condition to the module setting and incorporating the
$S$-modification of~\cite{AnsariToroghy2022}, we define a proper submodule $N$
of $M$ with $(N :_R M) \cap S = \emptyset$ to be $S$-sdfa-primary if there
exists a uniform element $s \in S$---the same for every triple $(a, b, m)$---
such that $(a^2 - b^2)m \in N$ implies $s(a-b)m \in N$ or $s(a+b)^k m \in N$
for some $k \geq 1$. We call such an $s \in S$ an \emph{associated element}. 

Section~2 develops the foundational theory. We establish basic closure and
inheritance properties (Proposition~\ref{prop:basic}), describe the behavior of
the condition under module homomorphisms (Proposition~\ref{prop:homomorphism})
and under passage to submodules and quotients (Corollary~\ref{cor:subquotient}),
and give three unconditionally equivalent characterizations together with two
further characterizations that become equivalent under mild additional hypotheses
(Theorem~\ref{thm:equiv}). We also characterize when a
product submodule of a Cartesian product $M_1 \times M_2$ is $S$-sdfa-primary
in the case where exactly one of the factors satisfies the disjointness condition
$(N_i :_{R_i} M_i) \cap S_i = \emptyset$
(Theorem~\ref{thm:product_sec2} and Corollary~\ref{cor:product_n}); an example
shows that this condition cannot be reduced to requiring each factor to be
$S_i$-sdfa-primary. We point out (Remark~\ref{rem:char2}) that in
characteristic $2$ the condition degenerates: every proper submodule $N$ with
$(N :_R M) \cap S = \emptyset$ is $S$-sdfa-primary, so the notion carries no
information in this setting.

In Section~3 we study localization theory and the behavior of
$S$-sdfa-primary submodules under ring-theoretic constructions. We prove that
every $S$-sdfa-primary submodule of a finitely generated module $M$ localizes to an sdfa-primary submodule of $S^{-1}M$
(Theorem~\ref{thm:localization}); if $s \in S$ is a chosen associated element, then every $S$-sdfa-primary submodule of a finitely generated module localizes to an sdfa-primary submodule of $\langle s\rangle^{-1}M$ where $\langle s\rangle = \{s^n, n \geq 0\}$. 

We establish a converse under a 
colon-stabilization hypothesis (Theorem~\ref{thm:locconv}). An example shows
that this hypothesis can fail for an $S$-sdfa-primary submodule, although it
always holds if $M$ is Noetherian.
We also obtain localization results at prime and maximal ideals, again for
finitely generated $M$, and a sufficient condition
in terms of the Jacobson radical (Proposition~\ref{prop:primelocal} and
Theorem~\ref{thm:maxjac}). In addition we show that the $S$-sdfa-primary property
transfers across the amalgamated algebra construction, $R \bowtie^f J$ along a ring homomorphism $f \colon R \to R'$ (Theorem~\ref{thm:amalgalgebra}). For
$f = \mathrm{id}$ we obtain the amalgamated duplication $R \bowtie I$ as a special case (Theorem~\ref{thm:duplication}).  The case of the idealization construction, $R(+)M$, is the topic of (Theorem~\ref{thm:idealization}).  These
theorems concern ideals $\mathfrak{a}$ of $R$ and their counterparts in the
extended rings. 

\section{Basic Properties and Characterizations}
\label{sec:basic}

The classical primary condition on a submodule $N$ requires that $rm \in N$
forces $r^k M \subseteq N$ for some $k \geq 1$ or $m \in N$. The sdfa-primary
condition replaces the single product $rm$ with a difference of squares
$(a^2-b^2)m$, tracking the two factors $a-b$ and $a+b$ separately and thereby
capturing finer arithmetic information about the annihilator ideal.

\begin{definition}\label{def:sdfa}
A proper submodule $N$ of $M$ is called \emph{square-difference factor absorbing
primary} (sdfa-primary), if for all $a, b \in R$ and $m \in M$ which satisfy
$(a^2 - b^2)m \in N$, it follows that $(a - b)m \in N$ or $(a + b)^k m \in N$
for some $k \geq 1$ (possibly depending on $a$, $b$, $m$).
\end{definition}

The $S$-primary theory of Ansari-Toroghy and Pourmortazavi~\cite{AnsariToroghy2022}
relaxes the primary condition by allowing the conclusion to hold only after
multiplication by a fixed element $s \in S$. We combine this $S$-modification
with the sdfa-primary condition of Definition~\ref{def:sdfa} in the following
definition, which is the central object of study in this paper.

\begin{definition}\label{def:Ssdfa}
Let $S \subset R$ be a multiplicatively closed subset with $0 \notin S$ and
$1 \in S$. A proper submodule $N$ of $M$ with $(N :_R M) \cap S = \emptyset$ is
called an \emph{$S$-sdfa-primary submodule} if there exists an element $s \in S$,
depending only on $N$, such that for all $a, b \in R$ and all $m \in M$,
\[
(a^2 - b^2)m \in N \implies s(a - b)m \in N \;\text{ or }\;
s(a + b)^k m \in N
\]
for some $k \geq 1$ (possibly depending on $a, b, m$). We call $s$ an \emph{associated
element} of $N$. 
\end{definition}

It is essential that the element $s$ is uniform in the sense that the same $s$ must work
for every triple $(a, b, m)$, while $k$ is permitted to depend on the triple. Note that an associated element $s$  need \emph{not} be unique, see Example \ref{ex:proper} and Proposition~\ref{prop:basic}(d)).

\begin{remark}\label{rem:nontrivial}
The requirement $(N :_R M) \cap S = \emptyset$ is imposed to exclude trivial cases. If $sM \subseteq N$ for some $s \in S$, then $s(a - b)m \in N$ holds for every
$a, b \in R$ and $m \in M$ regardless of whether $(a^2-b^2)m \in N$, so that the
implication is trivially satisfied.

For the trivial multiplicative closed subset $S = \{1\}$, Definition~\ref{def:Ssdfa} reduces
exactly to Definition~\ref{def:sdfa}.

If $(N :_R M) \cap S = \emptyset$, every sdfa-primary submodule $N$ is $S$-sdfa-primary 
(Proposition~\ref{prop:basic}(a)), but the converse can fail, as the following
example shows.
\end{remark}

\begin{example}\label{ex:proper}
Let $R = M = \mathbb{Z}$, $N = 15\mathbb{Z}$, and $S = \{3^n \mid n \geq 0\}$.
One has $(N :_R M) = 15\mathbb{Z}$, and $15\mathbb{Z} \cap S = \emptyset$ since
every power $3^n$ is coprime to $5$.

To see that $N$ is not sdfa-primary, consider the triple $a = 4$, $b = 1$,
$m = 1$, motivated by the factorization $15 = (4-1)(4+1)$. One has
$(a^2 - b^2)m = 15 \in N$, but $(a - b)m = 3 \notin N$ and
$(a+b)^k m = 5^k \notin 15\mathbb{Z}$ for all $k \geq 1$
(since $3 \nmid 5^k$ as $\gcd(3,5)=1$). Hence $N$ is not sdfa-primary.

However, $N$ is $S$-sdfa-primary with associated element $s = 3$: suppose
$15 \mid (a^2 - b^2)m$, i.e., $3 \mid (a-b)(a+b)m$ and $5 \mid (a-b)(a+b)m$.
Since $5$ is prime, $5 \mid (a-b)(a+b)m$ implies $5 \mid (a-b)$ or
$5 \mid (a+b)m$. In the first case $5 \mid (a-b)m$, so $3 \cdot 5 \mid 3(a-b)m$,
giving $3(a-b)m \in N$. In the second case $5 \mid (a+b)m$, so
$3 \cdot 5 \mid 3(a+b)m$, giving $3(a+b)m \in N$.

Note that the same reasoning yields that we could have chosen $s=5$ as an associated element. 
\end{example}

The following proposition establishes the basic closure and inheritance
properties of $S$-sdfa-primary submodules.

\begin{proposition}\label{prop:basic}
Let $S$ be a multiplicatively closed subset of $R$ and let $N$ be a proper
submodule of $M$ with $(N :_R M) \cap S = \emptyset$. Then the following
statements hold.
\begin{enumerate}[label=\textup{(\alph*)}]
  \item If $N$ is sdfa-primary, then $N$ is $T$-sdfa-primary for every
        multiplicatively closed subset $T$ of $R$ with $(N :_R M) \cap T = \emptyset$.
  \item If $N$ is $S$-sdfa-primary and $S \subseteq U(R)$, then $N$ is
        sdfa-primary.
  \item If $N$ is a prime submodule of $M$, then $N$ is $T$-sdfa-primary for
        every multiplicatively closed subset $T$ of $R$ with $(N :_R M) \cap T = \emptyset$.
  \item If $s \in S$ is an associated element of $N$ and $s' \in S$, then $ss'$
        is also an associated element of $N$.
  \item If $S_1 \subseteq S_2$ are multiplicatively closed subsets of $R$ with
        $(N :_R M) \cap S_2 = \emptyset$, and $N$ is $S_1$-sdfa-primary, then $N$
        is $S_2$-sdfa-primary.
\end{enumerate}
\end{proposition}

\begin{proof}
\textup{(a)} Let $T$ be any multiplicatively closed subset of $R$ with
$(N :_R M) \cap T = \emptyset$. For any $(a^2-b^2)m \in N$, the sdfa-primary condition gives
$(a-b)m \in N$ or $(a+b)^k m \in N$ for some $k \geq 1$, and in either case
$t(a-b)m \in N$ or $t(a+b)^k m \in N$ for any $t \in T$.
Thus  $N$ is $T$-sdfa-primary.

\textup{(b)} Let $s \in S$ be an associated element. If $(a^2 - b^2)m \in N$, then
$s(a-b)m \in N$ or $s(a+b)^k m \in N$ by the $S$-sdfa-primary condition.
Since $S \subseteq U(R)$, $s^{-1} \in R$. 
Multiplying each alternative by $s^{-1}$
yields $(a-b)m \in N$ or $(a+b)^k m \in N$, so $N$ is sdfa-primary.

\textup{(c)} Let $T$ be any multiplicatively closed subset of $R$ with
$(N :_R M) \cap T = \emptyset$.  
Suppose $N$ is prime and $(a^2 - b^2)m \in N$. Write
$(a^2 - b^2)m = (a-b)\cdot[(a+b)m]$ and apply primeness: either $a - b \in (N :_R M)$,
so $(a-b)m \in N$, or $(a+b)m \in N$. Fix any $t \in T$. 
In the first case $t(a-b)m \in N$ and in the second case $t(a+b)^1 m \in N$. 
Thus the same $t$ witnesses the $T$-sdfa-primary condition for every triple.

\textup{(d)} Suppose $(a^2 - b^2)m \in N$. By the $S$-sdfa-primary condition,
$s(a-b)m \in N$ or $s(a+b)^k m \in N$ for some $k \geq 1$.
Multiplying by $s'$ gives $ss'(a-b)m \in N$ or $ss'(a+b)^k m \in N$,
so $ss' \in S$ is also an associated element of $N$.

\textup{(e)} Since $S_1 \subseteq S_2$, an associated element $s \in S_1$
also belongs to $S_2$. The same element $s$ then witnesses the $S_2$-sdfa-primary
condition on $N$.
\end{proof}

The converses of parts~(a) and~(c) both fail: Example~\ref{ex:proper} shows that
$N = 15\mathbb{Z}$ is $S$-sdfa-primary (for $S = \{3^n : n \geq 0\}$) but not
sdfa-primary, so~(a) is not reversible; and the same $N$ is $S$-sdfa-primary but
not prime (since $(N :_\mathbb{Z} \mathbb{Z}) = 15\mathbb{Z}$ is not a prime ideal
of $\mathbb{Z}$), so~(c) is not reversible.
The implication in~(e) is also not reversible in general:
taking $S_1 = \{1\}$ and $S_2 = \{3^n : n \geq 0\}$, Example~\ref{ex:proper}
shows that $N = 15\mathbb{Z}$ is $S_2$-sdfa-primary but not $S_1$-sdfa-primary
(since $S_1$-sdfa-primary coincides with sdfa-primary).

A natural next question is how the $S$-sdfa-primary property interacts with
module homomorphisms. The answer is clean: preimages inherit
the condition as soon as $(f^{-1}(N') :_R M) \cap S = \emptyset$. This requirement is trivially satisfied if $f$
is surjective. Images under a surjective $f$ preserve the $S$-sdfa-primary property if the kernel
is already contained in the submodule. These two facts are the technical backbone of 
Corollary~\ref{cor:subquotient}.

\begin{proposition}\label{prop:homomorphism}
Let $S \subset R$ be a multiplicatively closed subset, $M$ and $M'$ be
$R$-modules, and $f \colon M \to M'$ a module homomorphism. Then the
following hold.
\begin{enumerate}[label=\textup{(\arabic*)}]
  \item If $N'$ is an $S$-sdfa-primary submodule of $M'$ with
        $(f^{-1}(N') :_R M) \cap S = \emptyset$, then $f^{-1}(N')$ is an
        $S$-sdfa-primary submodule of $M$.
  \item If $f$ is surjective and $N$ is an $S$-sdfa-primary submodule of $M$
        with $\ker(f) \subseteq N$, then $f(N)$ is an $S$-sdfa-primary submodule
        of $M'$.
\end{enumerate}
\end{proposition}

\begin{proof}
\textup{(1)} Assume $N'$ is $S$-sdfa-primary with associated element $s \in S$.
We first verify that $f^{-1}(N')$ is a proper submodule of $M$. If $f^{-1}(N') = M$,
then $1_R \in (f^{-1}(N') :_R M)$, and since $1 \in S$,
this contradicts $(f^{-1}(N') :_R M) \cap S = \emptyset$.
Hence $f^{-1}(N') \subsetneq M$.
Let $(a^2 - b^2)m \in f^{-1}(N')$. Since $f$ is an $R$-module homomorphism,
$f((a^2-b^2)m) = (a^2-b^2)f(m)$, so $(a^2-b^2)f(m) \in N'$.
Applying the $S$-sdfa-primary condition to $f(m) \in M'$:
$s(a-b)f(m) \in N'$ or $s(a+b)^k f(m) \in N'$ for some $k \geq 1$.
Since $f(s(a-b)m) = s(a-b)f(m)$ and $f(s(a+b)^k m) = s(a+b)^k f(m)$,
we obtain $s(a-b)m \in f^{-1}(N')$ or $s(a+b)^k m \in f^{-1}(N')$.

\textup{(2)} We first show $(f(N) :_R M') \cap S = \emptyset$. Suppose
$t \in (f(N) :_R M') \cap S$. Then $tM' \subseteq f(N)$, so
$f(tM) = tf(M) = tM' \subseteq f(N)$.
Since $f$ is $R$-linear,
$f(tM + \ker f) \subseteq f(N)$,
which gives $tM + \ker f \subseteq f^{-1}(f(N))$.
Since $\ker(f) \subseteq N$, we have $f^{-1}(f(N)) = N$,
so $tM \subseteq tM + \ker(f) \subseteq N$, giving $t \in (N :_R M)$,
contradicting $(N :_R M) \cap S = \emptyset$.

Since $(f(N) :_R M') \cap S = \emptyset$ and $1 \in S$, $f(N)$ is a proper submodule of $M'$.

Now let $(a^2 - b^2)m' \in f(N)$. Since $f$ is surjective, choose $m \in M$
with $f(m) = m'$. Then $f((a^2-b^2)m) = (a^2-b^2)m' \in f(N)$, so
$(a^2-b^2)m \in f^{-1}(f(N)) = N$ (since $\ker(f) \subseteq N$).
The $S$-sdfa-primary condition on $N$ gives $s(a-b)m \in N$ or $s(a+b)^k m \in N$.
Applying $f$ gives $s(a-b)m' \in f(N)$ or $s(a+b)^k m' \in f(N)$.
\end{proof}

The following corollary describes two important applications of Proposition~\ref{prop:homomorphism}: the behaviour of the $S$-sdfa-primary property under
the restriction to a submodule and the passage to a quotient. Note that in
both cases the associated element is preserved.

\begin{corollary}\label{cor:subquotient}
Let $S \subset R$ be multiplicatively closed, $M$ an $R$-module, and $N$ a
proper submodule of $M$ with $(N :_R M) \cap S = \emptyset$.
\begin{enumerate}[label=\textup{(\arabic*)}]
  \item Let $L$ be a submodule of $M$. If $N$ is
        $S$-sdfa-primary in $M$ with associated element $s \in S$, and
        $(N :_R L) \cap S = \emptyset$, then $L \cap N$ is $S$-sdfa-primary in
        $L$ with associated element $s$.
  \item Let $L \subseteq N$ be a submodule of $M$. Then $N$ is $S$-sdfa-primary
        in $M$ with associated element $s \in S$ if and only if $N/L$ is
        $S$-sdfa-primary in $M/L$ with the same associated element $s$.
\end{enumerate}
\end{corollary}

\begin{proof}
\textup{(1)} Since $rL \subseteq L$ for any $r \in R$, one has
\[r \in (L \cap N :_R L) \iff rL \subseteq N \iff r \in (N :_R L), \] 
so $(L \cap N :_R L) = (N :_R L)$. The hypothesis $(N :_R L) \cap S = \emptyset$
then gives $(L \cap N :_R L) \cap S = \emptyset$, and $L \cap N$ is proper
in $L$ since $L \not\subseteq N$. Applying Proposition~\ref{prop:homomorphism}(1)
to the inclusion $i\colon L \hookrightarrow M$ with $N' = N$ gives the result.

\textup{(2)} For the forward direction, apply Proposition~\ref{prop:homomorphism}(2)
to the canonical surjection $\pi\colon M \to M/L$. Since $L \subseteq N$ by
assumption, the kernel $L = \ker(\pi)$ is contained in $N$, so the hypotheses
of that proposition are satisfied and $\pi(N) = N/L$ is $S$-sdfa-primary in $M/L$.

For the converse, suppose $N/L$ is $S$-sdfa-primary in $M/L$ with associated
element $s$. We verify $(N :_R M) = (N/L :_R M/L)$: for any $r \in R$,
$rM \subseteq N$ clearly implies $r(M/L) \subseteq N/L$; conversely, if
$r(M/L) \subseteq N/L$ then $rm + L \in N/L$ for every $m \in M$, i.e.,
$rm \in N + L = N$ (using $L \subseteq N$), so $rM \subseteq N$.
Hence $(N :_R M) = (N/L :_R M/L)$, and since $N/L$ is $S$-sdfa-primary,
$(N/L :_R M/L) \cap S = \emptyset$, giving $(N :_R M) \cap S = \emptyset$.
Since $N/L \neq M/L$, we have $N \neq M$, so $N$ is a proper submodule of $M$.
For the $S$-sdfa-primary condition, note that the same $s$ witnesses the
condition for $N$: let $(a^2 - b^2)m \in N$. Then
$(a^2 - b^2)(m + L) = (a^2 - b^2)m + L \in N/L$
in $M/L$, so the $S$-sdfa-primary condition on $N/L$ gives
$s(a-b)(m + L) \in N/L$ or $s(a+b)^k(m + L) \in N/L$, i.e.,
$s(a-b)m \in N$ or $s(a+b)^k m \in N$.
\end{proof}

The definition of $S$-sdfa-primary submodules involves elements $a, b \in R$
and $m \in M$ simultaneously, which can make a direct verification awkward.
The following theorem offers more flexible entry points: a quotient-module
reformulation, a colon-ideal version, and two further criteria whose
equivalence with~(a)--(c) requires additional hypotheses on $R$ or $M$
and we comment on these 
in Remark~\ref{rem:noeth}).

\begin{theorem}\label{thm:equiv}
Let $R$ be a commutative ring with identity, $S$ a multiplicatively closed subset
of $R$, $M$ an $R$-module, and $N$ a proper submodule of $M$ with
$(N :_R M) \cap S = \emptyset$. Then the following are equivalent.
\begin{enumerate}[label=\textup{(\alph*)}]
  \item $N$ is $S$-sdfa-primary.
  \item There exists an $s \in S$ such that for all $a, b \in R$ and $\bar{m} \in M/N$,
        \[
        (a^2 - b^2)\bar{m} = \bar{0} \implies s(a-b)\bar{m} = \bar{0} \text{ or }
        \exists\, k \geq 1 \text{ such that } s(a+b)^k \bar{m} = \bar{0}.
        \]
  \item There exists an $s \in S$ such that for every $m \in M \setminus N$ and all
        $a, b \in R$,
        \begin{align*}
        (a-b)(a+b) \in (N :_R m) \implies{}& s(a-b) \in (N :_R m) \text{ or }\\
        &\exists\, k \geq 1 \text{ such that } s(a+b)^k \in (N :_R m).
        \end{align*}
\end{enumerate}
Moreover, the following hold under additional hypotheses.
\begin{itemize}
  \item \textup{(d)} below implies \textup{(a)--(c)} unconditionally; 
    conversely, \textup{(a)--(c)} imply \textup{(d)}, if $2 \in U(R)$.

    \medskip \noindent
\textup{(d)}:  There exists an $s \in S$ such that for all
    $c, d \in R$ and $m \in M$, 
$cdm \in N$ implies $scm \in N$  or there is a $k \geq 1$ such that $sd^k m \in N$.
  \item \textup{(e)}  below implies \textup{(a)--(c)} unconditionally;
    conversely, \textup{(a)--(c)} imply \textup{(d)} if $M$ is Noetherian.

    \medskip \noindent
\textup{(e)}: There exists an $s \in S$ such that
$(N :_M s) = \{m \in M : sm \in N\}$
is a proper submodule of $M$ that
        is sdfa-primary.
\end{itemize}
\end{theorem}

\begin{proof}
The equivalence (a)$\Leftrightarrow$(b) follow by applying the natural
projection $\pi \colon M \to M/N$: one has that $(a^2-b^2)m \in N$ if and only
if $(a^2-b^2)\bar{m} = \bar{0}$ in $M/N$, and the same $s$ witnesses both
conditions.

\medskip
For (a)$\Leftrightarrow$(c): the direction (a)$\Rightarrow$(c) is immediate
since $(a^2-b^2)m \in N$ with $m \notin N$ gives $(a-b)(a+b) \in (N:_R m)$,
and the $S$-sdfa-primary condition yields $s(a-b) \in (N:_R m)$ or
$s(a+b)^k \in (N:_R m)$. For (c)$\Rightarrow$(a): suppose $(a^2-b^2)m \in N$.
If $m \in N$, then $s(a-b)m \in N$ since $N$ is a submodule. If $m \notin N$,
then $(a-b)(a+b) \in (N :_R m)$, so (c) applies: we obtain
$s(a-b) \in (N :_R m)$ or $s(a+b)^k \in (N :_R m)$ for some $k \geq 1$,
i.e., $s(a-b)m \in N$ or $s(a+b)^k m \in N$.
In both directions the same $s \in S$ witnesses the condition.

\medskip 
(d)$\Rightarrow$(a) (unconditionally): 
Let $s \in S$ be as in (d) and suppose $(a^2 - b^2)m \in N$. Setting $c = a-b$ and $d = a+b$ gives $cdm \in N$,
so (d) yields $scm = s(a-b)m \in N$ or $sd^k m = s(a+b)^k m \in N$.

\medskip 
(a)$\Rightarrow$(d), assuming $2 \in U(R)$: 
Let $s \in S$ be an associated element. Suppose $cdm \in N$. Set
$a = \frac{c+d}{2}$ and $b = \frac{d-c}{2}$. Then $a - b = c$, $a + b = d$,
and $(a^2 - b^2)m = cdm \in N$, so the $S$-sdfa-primary
condition gives $scm \in N$ or $sd^k m \in N$.

\medskip 
(e)$\Rightarrow$(a) (unconditionally): 
Let $s \in S$ be such that $(N :_M s)$ is sdfa-primary.
Since $N \subseteq (N :_M s)$, any $(a^2 - b^2)m \in N$ also lies in $(N :_M s)$,
so the sdfa-primary property gives $(a-b)m \in (N :_M s)$ or $(a+b)^k m \in (N :_M s)$, i.e., $s(a-b)m \in N$ or $s(a+b)^k m \in N$.

\medskip
(a)$\Rightarrow$(e), assuming $M$ is Noetherian: 
Let $s \in S$ be an associated element. If $(N :_M s) = M$ then $sM \subseteq N$,
giving $s \in (N :_R M)$, a contradiction. Hence $(N :_M s)$ is proper.
The ascending chain $(N :_M s) \subseteq (N :_M s^2) \subseteq \cdots$ stabilizes
since $M$ is Noetherian, say $(N :_M s^n) = (N :_M s^{n+1})$. The chain is then constant from $n$ on:
if $(N :_M s^j) = (N :_M s^n)$ for some $j \geq n$ and $x \in (N :_M s^{j+1})$,
then $sx \in (N :_M s^j) = (N :_M s^n)$, so $s^{n+1}x \in N$ and
$x \in (N :_M s^{n+1}) = (N :_M s^n)$; hence $(N :_M s^{j+1}) = (N :_M s^n)$.
In particular, $(N :_M s^n) = (N :_M s^{2n})$. Replacing $s$ by
$s^n$ (which is also an associated element by applying
Proposition~\ref{prop:basic}(d) repeatedly),
we may assume $(N :_M s) = (N :_M s^2)$.
Now suppose $(a^2 - b^2)m \in (N :_M s)$, i.e., $(a^2 - b^2)(sm) \in N$.
Applying the $S$-sdfa-primary condition to $sm$ gives
$s^2(a-b)m \in N$ or $s^2(a+b)^k m \in N$.
In the first case $(a-b)m \in (N :_M s^2) = (N :_M s)$; in the second
$(a+b)^k m \in (N :_M s^2) = (N :_M s)$.
Hence $(N :_M s)$ is sdfa-primary.
\end{proof}

\begin{remark}\label{rem:char2}
If $2 \in U(R)$, then (d) of Theorem~\ref{thm:equiv} shows that the
$S$-sdfa-primary condition for differences of squares coincides with a more
general absorbing condition for arbitrary products $cd$: if $cdm \in N$ then
$scm \in N$ or $sd^km \in N$ for some $k \geq 1$.

\medskip 
If $2 \notin U(R)$, then we cannot define $a = \frac{c+d}{2}$, $b = \frac{d-c}{2}$ as we did in the proof of \textup{(a)}$\Rightarrow$\textup{(d)}. The 
implication \textup{(a)}$\Rightarrow$\textup{(d)} \emph{can} actually fail; see
Example~\ref{ex:nodcond} over the characteristic zero ring $\mathbb{Z}$. It does not fail in general. For instance, if $N$ is a prime submodule with
$(N :_R M) \cap S = \emptyset$, then (d) holds for any
$s \in S$, regardless whether $2$ is a unit or not. In this case the implication \textup{(d)}$\Rightarrow$\textup{(a)} remains valid unconditionally.

In characteristic $2$ the $S$-sdfa-primary condition degenerates. Indeed, in this
case $a^2 - b^2 = (a+b)^2$, so $(a^2-b^2)m \in N$ implies $s(a+b)^2 m \in N$, which is 
the second alternative with $k = 2$. Hence, if $\operatorname{char}(R) = 2$, \emph{every} proper submodule $N$ with
$(N :_R M) \cap S = \emptyset$ is $S$-sdfa-primary, whereas (d) might fail.  For example, let
$R = M = \mathbb{F}_2[x,y]$, $N = (xy)$ and $S = \{1\}$. Then $N$ is sdfa-primary by 
the above, but for $c = x$, $d = y$, $m = 1$ one has $cdm = xy \in N$, while
$x \notin N$ and $y^k \notin N$ for every $k \geq 1$, so (d) is not satisfied.
\end{remark}

\begin{example}\label{ex:nodcond}
Let $R = M = \mathbb{Z}$, $N = 6\mathbb{Z}$, and $S = \{1\}$.

\textup{(i)} (d) fails: Take $c = 2$, $d = 3$, $m = 1$.
Then $cdm = 6 \in N$, but $sc \cdot m = 2 \notin 6\mathbb{Z}$ and
$sd^k m = 3^k \notin 6\mathbb{Z}$ for every $k \geq 1$. Hence (d) is not satisfied. 

\textup{(ii)} $N = 6\mathbb{Z}$ is sdfa-primary: 
Suppose $(a^2 - b^2)m \in 6\mathbb{Z}$, so $2 \mid (a-b)(a+b)m$ and
$3 \mid (a-b)(a+b)m$. Since $a-b$ and $a+b$ have the same parity, they are
either both odd or both even.

If both are odd, then $2 \mid m$. Since $3$ is prime,
$3 \mid (a-b)(a+b)m$ forces $3 \mid (a-b)$, $3 \mid (a+b)$, or $3 \mid m$.  
In the first subcase $6 \mid (a-b)m$,  in the second $6 \mid (a+b)m$, and 
in the third $6 \mid m$ so $6 \mid (a-b)m$. If both are even, write
$a-b = 2\alpha$, $a+b = 2\beta$; then $6 \mid 4\alpha\beta m$ forces
$3 \mid \alpha\beta m$, and again one of $(a \pm b)m$ is divisible by $6$.
In all cases $(a-b)m \in N$ or $(a+b)m \in N$, so $N$ is sdfa-primary.
\end{example}

\begin{remark}\label{rem:noeth}
The implications in Theorem~\ref{thm:equiv}(d) and~(e) are asymmetric.
For~(d): the direction (d)$\Rightarrow$(a) holds without any hypothesis on $R$,
since one simply sets $c = a-b$ and $d = a+b$; the hypothesis $2 \in U(R)$ is
used only for (a)$\Rightarrow$(d). 
For~(e): the direction (e)$\Rightarrow$(a) holds without any hypothesis on $M$;
the Noetherian hypothesis is used only for (a)$\Rightarrow$(e) to stabilize
the ascending chain $(N :_M s) \subseteq (N :_M s^2) \subseteq \ldots$.
\end{remark} 

We illustrate (e) concretely in the case of  the submodule $15\mathbb{Z}$
from Example~\ref{ex:proper}.

\begin{example}\label{ex:equiv_verify}
Let $R = M = \mathbb{Z}$, $N = 15\mathbb{Z}$, $S = \{3^n : n \geq 0\}$.
By Example~\ref{ex:proper}, $N$ is $S$-sdfa-primary with associated element
$s = 3$. We verify (e) of Theorem~\ref{thm:equiv}.

We have $(N :_M 3) = \{m \in \mathbb{Z} : 3m \in 15\mathbb{Z}\} = 5\mathbb{Z}$.
Since $\gcd(3,5) = 1$, we also have $(N :_M 9) = 5\mathbb{Z}$, so the chain
stabilizes at $n = 1$. As $5\mathbb{Z}$ is a prime submodule of $\mathbb{Z}$,
it is sdfa-primary by Proposition~\ref{prop:basic}(c) with $T=\{1\}$, confirming (e) with $s = 3$. 
\end{example}

It remains to determine how the $S$-sdfa-primary property behaves with respect
to finite Cartesian products. The key step is to extract the $S_i$-sdfa-primary
condition on a single factor from the global product condition.

\begin{lemma}[Component-Extraction Lemma]\label{lem:product_component}
For $i = 1, 2$, let $R_i$ be a commutative ring with identity, $M_i$ an
$R_i$-module, $S_i$ a multiplicatively closed subset of $R_i$, and $N_i$ a proper
submodule of $M_i$. Set $R = R_1 \times R_2$, $M = M_1 \times M_2$,
$N = N_1 \times N_2$, and $S = S_1 \times S_2$. If $N$ is $S$-sdfa-primary in
$M$ with associated element $s = (s_1, s_2)$ and $(N_i :_{R_i} M_i) \cap S_i = \emptyset$
for some $i \in \{1, 2\}$, then $N_i$ is $S_i$-sdfa-primary in $M_i$ with
associated element $s_i$.
\end{lemma}

\begin{proof}
Without loss of generality assume $i = 1$. Let $a_1, b_1 \in R_1$ and
$m_1 \in M_1$ satisfy $(a_1^2 - b_1^2)m_1 \in N_1$. Set $a = (a_1, 0)$,
$b = (b_1, 0)$, $m = (m_1, 0) \in M$. Then
$(a^2 - b^2)m = ((a_1^2 - b_1^2)m_1, 0) \in N_1 \times N_2 = N$.
Since $N$ is $S$-sdfa-primary, there exists a $k \geq 1$ with
$s(a-b)m \in N$ or $s(a+b)^k m \in N$. Reading the first component gives
$s_1(a_1 - b_1)m_1 \in N_1$ or $s_1(a_1 + b_1)^k m_1 \in N_1$.
\end{proof}

With the Component-Extraction Lemma at hand, we can now characterize
$S$-sdfa-primary product submodules in terms of the factors, in the case where
exactly one factor satisfies the disjointness condition. If both factors
satisfy it, the situation is genuinely different: Example~\ref{ex:nounit2} shows
that the product need not be $S$-sdfa-primary even if each factor is $S_i$-sdfa-primary.

The following result has an asymmetric flavor: exactly one component carries
the $S_i$-sdfa-primary condition while the other factor's annihilator already
meets $S_i$, a phenomenon specific to the $S$-modification.

\begin{theorem}\label{thm:product_sec2}
Using the notation of Lemma~\ref{lem:product_component}, suppose that exactly
one of $(N_1 :_{R_1} M_1) \cap S_1$ or $(N_2 :_{R_2} M_2) \cap S_2$ is empty 
and the other is nonempty. Then $(N :_R M) \cap S = \emptyset$, and the
following are equivalent.
\begin{enumerate}[label=\textup{(\alph*)}]
  \item $N$ is $S$-sdfa-primary in $M$.
  \item Exactly one of the following holds:
  \begin{enumerate}[label=\textup{(b\arabic*)}]
    \item $N_2$ is $S_2$-sdfa-primary in $M_2$ and
          $(N_1 :_{R_1} M_1) \cap S_1 \neq \emptyset$;
    \item $N_1$ is $S_1$-sdfa-primary in $M_1$ and
          $(N_2 :_{R_2} M_2) \cap S_2 \neq \emptyset$.
  \end{enumerate}
\end{enumerate}
\end{theorem}

\begin{proof}
Since exactly one of $(N_1:_{R_1}M_1)\cap S_1$ or $(N_2:_{R_2}M_2)\cap S_2$ is empty,
the Cartesian product formula $(N:_R M)\cap S =
((N_1:_{R_1}M_1)\cap S_1)\times((N_2:_{R_2}M_2)\cap S_2)$ gives
$(N:_R M)\cap S = \emptyset$.
Note that (b1) and (b2) are mutually exclusive. If both nonemptiness assumptions
hold, then their Cartesian product is nonempty, contradicting $(N:_R M)\cap S = \emptyset$.

\medskip 
(a)$\Rightarrow$(b): Let $s = (s_1, s_2) \in S$ be an associated element.
By assumption, exactly one factor has empty intersection. If
$(N_1 :_{R_1} M_1) \cap S_1 = \emptyset$ (so $(N_2 :_{R_2} M_2) \cap S_2 \neq \emptyset$),
Lemma~\ref{lem:product_component} with $i = 1$ gives that $N_1$ is
$S_1$-sdfa-primary, giving (b2).
If $(N_2 :_{R_2} M_2) \cap S_2 = \emptyset$ (so $(N_1 :_{R_1} M_1) \cap S_1 \neq \emptyset$),
Lemma~\ref{lem:product_component} with $i = 2$ gives that $N_2$ is
$S_2$-sdfa-primary, giving (b1).

\medskip
(b1)$\Rightarrow$(a): Let $s_1' \in (N_1 :_{R_1} M_1) \cap S_1$ and let
$s_2 \in S_2$ be an associated element of $N_2$. Set $s = (s_1', s_2) \in S$.
For $(a^2 - b^2)m \in N$ (with $a = (a_1,a_2)$, $b = (b_1,b_2)$, $m = (m_1,m_2)$),
the second component gives $(a_2^2 - b_2^2)m_2 \in N_2$. Since $N_2$ is
$S_2$-sdfa-primary with associated element $s_2$, there exists a $k \geq 1$ such that
$s_2(a_2 - b_2)m_2 \in N_2$ or $s_2(a_2+b_2)^k m_2 \in N_2$.
Since $s_1' M_1 \subseteq N_1$, in particular $s_1'(a_1 - b_1)m_1 \in N_1$
and $s_1'(a_1+b_1)^k m_1 \in N_1$ for this same $k$. In the first alternative,
$s(a-b)m = (s_1'(a_1-b_1)m_1,\, s_2(a_2-b_2)m_2) \in N$.
In the second, $s(a+b)^k m = (s_1'(a_1+b_1)^k m_1,\, s_2(a_2+b_2)^k m_2) \in N$.

\medskip
The proof of (b2)$\Rightarrow$(a) follows by symmetry from the one of (b1)$\Rightarrow$(a) by exchanging the roles of the two factors.
\end{proof}

The following example shows that the assumption in Theorem~\ref{thm:product_sec2}
cannot be relaxed by simply requiring both factors to be $S_i$-sdfa-primary.

\begin{example}\label{ex:nounit2}
Let $R = M = \mathbb{Z} \times \mathbb{Z}$,
$N = 5\mathbb{Z} \times 7\mathbb{Z}$, and
$S = \{3^n : n \geq 0\} \times \{3^n : n \geq 0\}$.
Since $\gcd(5,3) = \gcd(7,3) = 1$, we have $(N_i :_{R_i} M_i) \cap S_i = \emptyset$
for $i = 1, 2$.
Each of $N_1 = 5\mathbb{Z}$ and $N_2 = 7\mathbb{Z}$ is a prime submodule of
$\mathbb{Z}$, hence $S_i$-sdfa-primary by Proposition~\ref{prop:basic}(c).
Nevertheless $N$ is not $S$-sdfa-primary: take $a = (6,1)$, $b = (1,6)$,
$m = (1,1)$. Then $(a^2-b^2)m = (35,-35) \in N$.
For any $s = (3^i, 3^j) \in S$: $s(a-b)m = (5\cdot 3^i, -5\cdot 3^j) \notin N$
since $7 \nmid 5\cdot 3^j$; and $s(a+b)^k m = (7^k\cdot 3^i, 7^k\cdot 3^j) \notin N$
since $5 \nmid 7^k\cdot 3^i$. Hence no single $s \in S$ witnesses the
$S$-sdfa-primary condition for this triple.
\end{example}

Theorem~\ref{thm:product_sec2} extends by induction to products of any finite
length.

\begin{corollary}\label{cor:product_n}
For $i = 1, \ldots, n$, let $R_i$ be a commutative ring with identity, $M_i$
an $R_i$-module, $S_i$ a multiplicatively closed subset of $R_i$, and $N_i$
a proper submodule of $M_i$. Set
$R = \prod_{i=1}^n R_i$, $M = \prod_{i=1}^n M_i$, $N = \prod_{i=1}^n N_i$,
$S = \prod_{i=1}^n S_i$. Suppose that exactly one $j \in \{1,\ldots,n\}$
satisfies $(N_j :_{R_j} M_j) \cap S_j = \emptyset$
while $(N_i :_{R_i} M_i) \cap S_i \neq \emptyset$ for all $i \neq j$.
Then $N$ is $S$-sdfa-primary in $M$ if and only if $N_j$ is
$S_j$-sdfa-primary in $M_j$.
\end{corollary}

\begin{proof}
We proceed by induction on $n$. The base case $n = 2$ is
Theorem~\ref{thm:product_sec2}. For the inductive step, write
$R = R_1 \times R_{\geq 2}$ where $R_{\geq 2} = \prod_{i=2}^n R_i$, with corresponding
decompositions $M = M_1\times M'$, $N = N_1\times N'$, $S = S_1\times S'$.
By assumption, exactly one index $j$ satisfies $(N_j:_{R_j}M_j)\cap S_j=\emptyset$.

Applying Theorem~\ref{thm:product_sec2} to the two-fold product $R_1\times R_{\geq 2}$:
if $j=1$, then $(N_1:_{R_1}M_1)\cap S_1=\emptyset$ and $(N':_{R_{\geq 2}}M')\cap S'\neq\emptyset$ because the latter is the product of the nonempty sets
$(N_i:_{R_i}M_i)\cap S_i$ for  $i\geq 2$. Hence, by (b2), $N$ is
$S$-sdfa-primary if and only if $N_1$ is $S_1$-sdfa-primary, which is the
conclusion.
If $j\geq 2$, then $(N_1:_{R_1}M_1)\cap S_1\neq\emptyset$ and
$(N':_{R_{\geq 2}}M')\cap S'=\emptyset$, because the Cartesian product formula gives
$(N:_R M)\cap S = ((N_1:_{R_1}M_1)\cap S_1)\times((N':_{R_{\geq 2}}M')\cap S')=\emptyset$ where the first factor is nonempty. Hence, by (b1), $N$ is $S$-sdfa-primary if and only if $N'$ is
$S'$-sdfa-primary. Moreover, exactly one index in $\{2,\ldots,n\}$, namely $j$,
satisfies $(N_j:_{R_j}M_j)\cap S_j=\emptyset$ while all others have nonempty
intersection. The inductive hypothesis applied to $N'$ in $R_{\geq 2}$ yields the result.
\end{proof}

In Lemma \ref{lem:product_component} through Corollary \ref{cor:product_n},
the ring was a product $R_1 \times R_2$ 
and the module was a product of modules, so that the conditions decoupled.
We now consider an arbitrary ring $R$ and one case in which the $S$-sdfa-primary
condition can still be checked directly. Here $R^2$ is regarded as an
$R$-module, not as the ring $R \times R$. Further cases are left for future
work.

\begin{example}
  Let $R$ be a domain, let $I$ be an ideal of $R$, and let $\Delta(I)$ be the
  $R$-submodule of $R^2$ defined as $\Delta(I):= \{(x, x) : x \in I\}$. Then $\Delta(I)$ is $S$-sdfa-primary
  if and only if there exists $s \in S$ such that, for all $a, b, x \in R$, 
  \begin{equation} \label{eq:diagonal}
    (a^2 -b^2)x \in I \Rightarrow s(a - b)x \in  I  \text{ or } s(a + b)^kx \in I \text{ for some } k \geq  1.
    \end{equation}

This holds for every ideal $I$, whether it is proper or not. In particular, if
$I \cap S = \emptyset$ (which forces $I$ to be proper), then $\Delta(I)$ is
$S$-sdfa-primary if and only if $I$ is $S$-sdfa-primary in $R$.

First, $(\Delta(I) :_R R^2) = 0$, since $r(0, 1) = (0, r) \in \Delta(I)$
implies $r = 0$. As $0 \notin S$, we get $(\Delta(I) :_R R^2) \cap S =
\emptyset$. Moreover, $\Delta(I) \neq R^2$ because $(1, 0) \notin
\Delta(I)$, as $1 \neq  0$ in $R$. 
Thus $\Delta(I)$ is proper and the condition on the colon ideal holds automatically.

The map $\varphi(x, y) = (y, x - y)$ is an $R$-module automorphism of $R^2$ 
with inverse $(u, v) \mapsto (u + v, u)$, and $\varphi(\Delta(I)) = I \oplus 0$. Since $S$-sdfa-primality is preserved by module isomorphisms, it suffices to consider $I \oplus 0$. Let $a, b \in R$ and $m = (x, y) \in R^2$ with $(a^2 - b^2)m \in I \oplus 0$, that is, $(a^2 - b^2)x \in I$ and $(a^2 - b^2)y = 0$.
If $y \neq 0$, then $a^2 = b^2$ because $R$ is a domain, so $a = b$ or $a = -b$. Hence $(a - b)m = 0$ or $(a + b)m = 0$, which lies in $I \oplus 0$, and the required conclusion holds (with $k = 1$ in the second case). If $y = 0$, then the required conclusion for $m$ is precisely the conclusion of \eqref{eq:diagonal} for $x$. Therefore, given \eqref{eq:diagonal}, the submodule $I \oplus 0$ satisfies the defining implication with the same $s$; properness was shown above. Conversely, applying the defining condition to $m = (x, 0)$ yields \eqref{eq:diagonal}, again with the same $s$.

The domain hypothesis cannot simply be dropped. Let $R = \mathbb{Z}/12\mathbb{Z}$, $S = \{1\}$ and $I = 6R$. Then $I$ is $S$-sdfa-primary, as a direct check over all $a, b, x \in \mathbb{Z}/12\mathbb{Z}$ shows, but $\Delta(I)$ is not: for $a = 1$, $b = 7$
and $m = (0, 1)$ we have $(a^2- b^2)m = 0$, whereas $(a - b)m = (0, 6)$ and
$(a + b)^km = (0, 8k)$ do not lie in $\Delta(I)$ for any $k \geq  1$.
  
\end{example}

\section{Localization and Ring-Theoretic Constructions}
\label{sec:local}

The results of this section fall into two groups. The first concerns localization,
where we show that the $S$-sdfa-primary property behaves well under passage to
$S^{-1}M$ for finitely generated $M$ and we also examine to what extent the converse holds. The second concerns the 
transfer across ring-theoretic constructions, where we establish that the property
is preserved, for ideals of $R$, by the idealization, the amalgamated duplication,
and the amalgamated algebra along a ring homomorphism, the last of these containing
the duplication and the equivalence of the first two conditions of the idealization
theorem as special cases.

\subsection{Localization} 
A natural requirement for any well-behaved submodule property is compatibility
with localization. The following lemma and theorem show that $S$-sdfa-primary
submodules of finitely generated modules satisfy this requirement: after passing to
$S^{-1}M$, the uniform element $s$ is available for every triple and the defining
condition reduces to that of an ordinary sdfa-primary submodule. The
lemma will serve as the template for all subsequent localization results.

\begin{lemma}\label{lem:loccond}
Let $T \subset R$ be a multiplicatively closed subset, $M$ an $R$-module, $N$ a
submodule of $M$, and $s \in T$ such that, for all $a, b \in R$ and
$m \in M$,
\[
(a^2 - b^2)m \in N \implies s(a-b)m \in N \;\text{ or }\; s(a+b)^k m \in N
\text{ for some } k \geq 1.
\]
Then, for all $\alpha, \beta \in T^{-1}R$ and $\mu \in T^{-1}M$,
\[
(\alpha^2 - \beta^2)\mu \in T^{-1}N \implies (\alpha - \beta)\mu \in T^{-1}N
\;\text{ or }\; (\alpha + \beta)^k \mu \in T^{-1}N \text{ for some } k \geq 1.
\]
Here, neither the properness of $N$ nor finite generation of $M$ is needed.
\end{lemma}

\begin{proof}
Recall that, for $x \in M$ and $t' \in T$, we have $\frac{x}{t'} \in T^{-1}N$ if and
only if $w'x \in N$ for some $w' \in T$. Write $\alpha = \frac{a}{u}$, $\beta = \frac{b}{v}$, $\mu = \frac{m}{t}$ with
$a, b \in R$, $m \in M$, and $u, v, t \in T$, and suppose
that $\left(\frac{a^2}{u^2} - \frac{b^2}{v^2}\right)\frac{m}{t} \in T^{-1}N$.
Since
$\left(\frac{a^2}{u^2} - \frac{b^2}{v^2}\right)\frac{m}{t}
= \frac{(v^2a^2 - u^2b^2)m}{u^2v^2t}$, there exists a $w \in T$ such that
$w(v^2 a^2 - u^2 b^2)m \in N$. Setting
$a' = va$, $b' = ub$, and $m' = wm$, we have $(a'^2 - b'^2)m' \in N$, and
the hypothesis yields some $k \geq 1$ for which
$s(a' - b')m' \in N$ or $s(a' + b')^k m' \in N$.

In the first case, $sw(va - ub)m \in N$ with $sw \in T$, so
\[
\left(\frac{a}{u} - \frac{b}{v}\right)\frac{m}{t}
= \frac{(va-ub)m}{uvt}
= \frac{sw(va-ub)m}{sw \cdot uvt} \in T^{-1}N.
\]
In the second case, $s(va+ub)^k(wm) \in N$ and $sw \in T$, so
\[
\left(\frac{a}{u}+\frac{b}{v}\right)^k \frac{m}{t}
= \frac{(va+ub)^k m}{(uv)^k t}
= \frac{s(va+ub)^k(wm)}{sw\cdot(uv)^k t} \in T^{-1}N. \qedhere
\]
\end{proof}

The associated elements of an $S$-sdfa structure are not unique. Nonetheless, in many examples there are preferred choices of such an element. We prove two versions of a localization result for $S$-sdfa-primary submodules: One does not depend on the choice of an associated element and might be seen as a canonical localization result;  the second one does, but here we just localize by inverting the associated element. We denote by $\langle s\rangle$ the multiplicatively closed subset generated by an $s \in S$,
\[ \langle s\rangle := \{s^n, n \geq 0\}. \] 

\begin{theorem}\label{thm:localization}
Let $S \subset R$ be a multiplicatively closed subset, $M$ a finitely
generated $R$-module, and $N$ a proper submodule of $M$ with
$(N :_R M) \cap S = \emptyset$.

\begin{enumerate}[label=\textup{(\alph*)}]
\item 
If $N$ is $S$-sdfa-primary, 
then $S^{-1}N$ is an sdfa-primary submodule of $S^{-1}M$.
\item
If $N$ is $S$-sdfa-primary, with associated element $s \in S$,
then $\langle s\rangle^{-1}N$ is an sdfa-primary submodule of $\langle s\rangle^{-1}M$.
\end{enumerate}  

\end{theorem}

\begin{proof}
\textup{(a)} We first show that $S^{-1}N$ is a proper submodule of $S^{-1}M$. Suppose
for contradiction that $S^{-1}N = S^{-1}M$. Since $M$ is finitely generated,
localization commutes with the formation of the colon ideal
(see, e.g., \cite[Proposition~3.14]{AtiyahMacdonald}), so
$S^{-1}(N :_R M) = (S^{-1}N :_{S^{-1}R} S^{-1}M) = S^{-1}R$. In particular,
$\frac{1}{1} \in S^{-1}(N :_R M)$,
and thus $\frac{1}{1} = \frac{r}{s_0}$ for some $r \in (N :_R M)$ and $s_0 \in S$, so
$t_1(s_0 - r) = 0$ for some $t_1 \in S$, that is, $t_1 r = t_1 s_0$. Since $r \in (N :_R M)$, we have
$t_1 r \in (N :_R M)$, and $t_1 r = t_1 s_0 \in S$, contradicting
$(N :_R M) \cap S = \emptyset$. Hence $S^{-1}N \subsetneq S^{-1}M$.
The remaining requirement in the definition of an sdfa-primary submodule follows
from Lemma~\ref{lem:loccond}, applied to $T = S$ and an associated element $s$.

\textup{(b)}
The same proof as in \textup{(a)} shows that  $\langle s \rangle^{-1}N$ is a proper submodule of $\langle s\rangle^{-1}M$ and Lemma~\ref{lem:loccond} still works with  $T = \langle s\rangle$.

\end{proof}

The converse of Theorem~\ref{thm:localization} does not hold for arbitrary
modules; the example below involves a module that is not finitely generated,
and the converse does hold for Noetherian modules (Remark~\ref{rem:uniform}).
Localization yields, for each triple $(a,b,m)$, only an element of $S$ that may
depend on the triple, whereas the $S$-sdfa-primary condition requires a single,
uniform element of $S$ that works for all triples. The following example, in which
$S^{-1}N$ is sdfa-primary but $N$ is not $S$-sdfa-primary, illustrates this
phenomenon.

\begin{example}\label{ex:noconverse}
Let $p$ and $q$ be distinct odd primes, let $R = \mathbb{Z}$, and let
\[
M = \Bigl(\bigoplus_{n=1}^{\infty} \mathbb{Z}/p^n\mathbb{Z}\Bigr) \oplus \mathbb{Z}/q\mathbb{Z},
\qquad N = 0, \qquad S = \langle p\rangle.
\]
Since $M$ contains elements of order $p^n$ for every $n \geq 1$, any integer $r$
with $rM = 0$ is divisible by $p^n$ for all $n$, and so $r = 0$. Thus
$(N :_R M) = 0$, which is disjoint from $S$ because $0 \notin S$.

\medskip
\textbf{The submodule $S^{-1}N$ is sdfa-primary in $S^{-1}M$.} Every element of the summand
$\bigoplus_{n \geq 1}\mathbb{Z}/p^n\mathbb{Z}$ is killed by a power of $p$, so it becomes zero in $S^{-1}M$; and $p$ acts
bijectively on $\mathbb{Z}/q\mathbb{Z}$ because $q \neq p$. Hence
$S^{-1}M \cong \mathbb{Z}/q\mathbb{Z} = \mathbb{F}_q$, with
$S^{-1}R = \mathbb{Z}[1/p]$ acting through the natural ring homomorphism
$\mathbb{Z}[1/p] \to \mathbb{F}_q$; in particular, $S^{-1}N = 0$ is a proper
submodule of $S^{-1}M$.

Let $\alpha, \beta \in \mathbb{Z}[1/p]$ and $\mu \in \mathbb{F}_q$ with
$(\alpha^2 - \beta^2)\mu = 0$. If $\mu = 0$ there is nothing to prove. If $\mu \neq 0$, then
$\bar\alpha^2 = \bar\beta^2$ in the field $\mathbb{F}_q$, where $\bar\alpha$ and
$\bar\beta$ denote the images of $\alpha$ and $\beta$ in $\mathbb{F}_q$, so
$\bar\alpha = \pm\bar\beta$, that is, $(\alpha - \beta)\mu = 0$ or $(\alpha + \beta)\mu = 0$.
Thus $S^{-1}N$ is sdfa-primary (with $k = 1$).

\medskip
\textbf{The submodule $N$ is not $S$-sdfa-primary.} Let $s = p^j \in S$ be arbitrary and choose
$n > j$. Let $e_n$ denote the standard generator of the summand $\mathbb{Z}/p^n\mathbb{Z}$ of
$\bigoplus_{n \geq 1}\mathbb{Z}/p^n\mathbb{Z}$, let $\bar 1$ denote the class of $1$ in
$\mathbb{Z}/q\mathbb{Z}$, and consider $m = (e_n, \bar 1) \in M$; then $m$ has order $p^n q$.
Since $p$ and $q$ are odd, $p^n + q$ is even, so
$a = \frac{p^n + q}{2}$ and $b = \frac{q - p^n}{2}$ are integers; moreover
$a - b = p^n$, $a + b = q$, and $a^2 - b^2 = p^n q$. Hence $(a^2 - b^2)m = 0 \in N$.
However,
\[
s(a-b)m = p^{j+n}m = \bigl(0,\ \overline{p^{j+n}}\bigr) \neq 0,
\]
because $q \nmid p^{j+n}$, and for every $k \geq 1$,
\[
s(a+b)^k m = p^j q^k m = \bigl(p^j q^k e_n,\ 0\bigr) \neq 0,
\]
because $p^n \nmid p^j q^k$ (as $j < n$ and $q$ is coprime to $p$). Since $s \in S$
was arbitrary, no element of $S$ can serve as an associated element, and hence $N$ is
not $S$-sdfa-primary.
\end{example}

\begin{remark}\label{rem:uniform}
In Example~\ref{ex:noconverse}, for each fixed $s = p^j$ the unbounded
$p$-torsion of $M$ supplies a triple $(a,b,m)$ for which $s$ fails to witness the
$S$-sdfa-primary condition. The localization $S^{-1}N$ no longer sees this torsion,
and the elements of $S$ arising in passing to $S^{-1}N$ may depend on the triple.
Any counterexample to the converse (with $N$ proper and
$(N :_R M) \cap S = \emptyset$) must be built on a module that is not Noetherian.

Indeed, if $M$ is a Noetherian module, then the family
$\{(N :_M s') : s' \in S\}$ has a maximal member $(N :_M s_0)$ with $s_0 \in S$.
For every $s' \in S$ we have $(N :_M s_0) \subseteq (N :_M s's_0)$ and
$(N :_M s') \subseteq (N :_M s's_0)$; maximality gives
$(N :_M s's_0) = (N :_M s_0)$, hence $(N :_M s') \subseteq (N :_M s_0)$. Thus
condition~\eqref{eq:stabcond} of Theorem~\ref{thm:locconv} holds automatically with
$s = s_0$, and by that theorem the converse of Theorem~\ref{thm:localization}
holds for Noetherian $M$.
\end{remark}

The failure of the converse in Example~\ref{ex:noconverse} traces back to the
absence of a colon-stabilization property. If the colon submodules $(N :_M s')$
for varying $s' \in S$ are all eventually controlled by a single $(N :_M s)$, then 
the localization argument can be reversed: each triple-dependent witness may be
replaced by this uniform $s$. The following theorem makes this precise.

\begin{theorem}\label{thm:locconv}
Let $S \subset R$ be a multiplicatively closed subset, $M$ an $R$-module, and
$N$ a proper submodule of $M$ with $(N :_R M) \cap S = \emptyset$. Suppose there
exists an $s \in S$ such that
\begin{equation}\label{eq:stabcond}
(N :_M s') \subseteq (N :_M s) \quad \text{for every } s' \in S.
\end{equation}
Then $N$ is $S$-sdfa-primary if and only if $S^{-1}N$ is sdfa-primary in $S^{-1}M$.
\end{theorem}

\begin{proof}
Fix an $s \in S$ satisfying~\eqref{eq:stabcond}.

\medskip
Let $N$ be $S$-sdfa-primary. We first show that $S^{-1}N$ is proper.
Suppose $S^{-1}N = S^{-1}M$. Then for every $m \in M$ we have $\frac{m}{1} \in S^{-1}N$, so
$s'm \in N$ for some $s' \in S$. That is, $m \in (N :_M s')$, and hence
$m \in (N :_M s)$ by~\eqref{eq:stabcond}; that is, $sm \in N$. Hence
$sM \subseteq N$, that is, $s \in (N :_R M) \cap S$, contradicting
$(N :_R M) \cap S = \emptyset$.

It remains to verify the sdfa-primary condition itself. Let $s_N \in S$ be an
associated element of $N$, which exists because $N$ is $S$-sdfa-primary; it need
not coincide with the element $s$ of~\eqref{eq:stabcond}.
Lemma~\ref{lem:loccond}, applied with $T = S$ and $s_N$ in place of $s$, then gives
the sdfa-primary condition for $S^{-1}N$. Note that this direction does not
require $M$ to be finitely generated.

\medskip
Suppose that
$S^{-1}N$ is sdfa-primary. Let $a, b \in R$ and $m \in M$ with
$(a^2 - b^2)m \in N$. Then $\frac{(a^2-b^2)m}{1} \in S^{-1}N$, and the
sdfa-primary condition on $S^{-1}N$ yields some $k \geq 1$ with
$\frac{(a-b)m}{1} \in S^{-1}N$ or $\frac{(a+b)^k m}{1} \in S^{-1}N$.

In the first case, there exists an $s_1 \in S$ with $s_1(a-b)m \in N$. By
condition~\eqref{eq:stabcond} with $s' = s_1$, we obtain $s(a-b)m \in N$.
In the second case, there exists an $s_1 \in S$ with $s_1(a+b)^k m \in N$, and
condition~\eqref{eq:stabcond} gives $s(a+b)^k m \in N$. In either case the
same element $s$ witnesses the conclusion, so $N$ is $S$-sdfa-primary with
associated element $s$.
\end{proof}

\begin{remark}\label{rem:stabrem}
Condition~\eqref{eq:stabcond} does not follow formally from the $S$-sdfa-primary
property alone. Indeed, if $s'm \in N$ for some $s' \in S$ and $m \in M$, then
$(s')^2 m \in N$, and applying Definition~\ref{def:Ssdfa} with $a = s'$, $b = 0$
yields either $ss'm \in N$ or $s(s')^k m \in N$ for some $k \geq 1$. Neither
conclusion forces $sm \in N$, and neither produces the uniform inclusion
$(N :_M s') \subseteq (N :_M s)$ required by~\eqref{eq:stabcond}. This condition
must therefore in general be imposed as an additional hypothesis; it can fail
if $M$ is not Noetherian (Example~\ref{ex:stabfail}), whereas it holds
automatically for  Noetherian  $M$ (Remark~\ref{rem:uniform}).

Condition~\eqref{eq:stabcond} does hold for every $S$-primary submodule $N$ (in the
sense recalled in the Introduction, with associated element $s$): if $s'm \in N$ for
some $s' \in S$, then $sm \in N$ or $ss' \in \sqrt{(N :_R M)}$; the latter would give
$(ss')^n \in (N :_R M) \cap S$ for some $n$, contradicting
$(N :_R M) \cap S = \emptyset$, so $sm \in N$. Hence
Theorem~\ref{thm:locconv} applies in particular to any $S$-primary submodule that
is also $S$-sdfa-primary.
\end{remark}

The following example shows that condition~\eqref{eq:stabcond} can genuinely
fail for an $S$-sdfa-primary submodule.

\begin{example}\label{ex:stabfail}
Let $p$ be a prime, $R = \mathbb{Z}$,
$M = \mathbb{Z} \oplus \bigoplus_{n=1}^{\infty} \mathbb{Z}/p^n\mathbb{Z}$, $N = 0$, and
$S = \langle p\rangle$.

Since $M$ contains elements of order $p^n$ for every $n \geq 1$, the assumption 
$rM = 0$ forces $p^n \mid r$ for all $n$, hence $(N :_R M) = 0$ and the
disjointness hypothesis holds.

We claim $N = 0$ is $S$-sdfa-primary with associated element $s = p$. Let
$m \in M$ and $a, b \in \mathbb{Z}$ with $(a^2-b^2)m = 0$. If $m$ has a nonzero component in the
summand $\mathbb{Z}$, then $a^2 = b^2$, so $a = b$ or $a = -b$, and
$(a-b)m = 0$ or $(a+b)m = 0$. Otherwise $m$ lies in the torsion summand and has
$p$-power order $p^L$ for some $L \geq 0$, with $rm = 0$
if and only if $p^L \mid r$. Here the cases
$m = 0$, $a = b$, and $a = -b$ are immediate. In the remaining case
$a \neq \pm b$, one has $p^L \mid (a-b)(a+b)$, so
\[
v_p(a-b) + v_p(a+b) \geq L,
\]
where $v_p$ denotes the $p$-adic valuation. If $v_p(a-b) \geq L-1$ then
$p^L \mid p(a-b)$, giving $p(a-b)m = 0$. Otherwise $v_p(a-b) \leq L-2$,
which forces $L \geq 2$ and $v_p(a+b) \geq L - v_p(a-b) \geq 2$, and
choosing $k = \lceil(L-1)/v_p(a+b)\rceil$ gives $p^L \mid p(a+b)^k$, hence
$p(a+b)^km = 0$.

Colon-stabilization fails, however. For each $k \geq 0$, the standard generator
$e_{k+1}$ of the summand $\mathbb{Z}/p^{k+1}\mathbb{Z}$ satisfies
$p^{k+1}e_{k+1} = 0$ but $p^k e_{k+1} \neq 0$, so
$(N :_M p^k) \subsetneq (N :_M p^{k+1})$ for every $k \geq 0$. The colon
submodules form a strictly ascending chain. In particular, for $s = p^j \in S$ and
$s' = p^{j+1} \in S$ we have $e_{j+1} \in (N :_M s') \setminus (N :_M s)$, so no
element of $S$ satisfies~\eqref{eq:stabcond}.
Note that $S^{-1}M \cong \mathbb{Z}[1/p] \neq 0$, because every element of the
torsion summand is killed by a power of $p$. Hence $S^{-1}N = 0$ is a proper
submodule of $S^{-1}M$, so the failure of~\eqref{eq:stabcond} is not caused by a
degenerate localization.
\end{example}

\begin{remark}
\label{rem:fgnecessary}
Finite generation of $M$ cannot be dropped in Theorem~\ref{thm:localization}. Let
$R = \mathbb{Z}$, let $p$ be a prime, and let $M_0 = \bigoplus_{n=1}^{\infty} \mathbb{Z}/p^n\mathbb{Z}$, $N = 0$, and
$S = \langle p\rangle$. As in Example~\ref{ex:noconverse}, $(N :_R M_0) = 0$, so
$(N :_R M_0) \cap S = \emptyset$, and the argument for torsion
elements in Example~\ref{ex:stabfail} shows that $N = 0$ is $S$-sdfa-primary in $M_0$.
However, every element of $M_0$ is killed by a power of $p$, so
$S^{-1}M_0 = 0 = S^{-1}N$; thus $S^{-1}N$ is not a proper submodule of $S^{-1}M_0$,
and the conclusion of Theorem~\ref{thm:localization} fails.
\end{remark}

Although condition~\eqref{eq:stabcond} may appear abstract, it is satisfied in
many natural arithmetic settings, and in those cases Theorem~\ref{thm:locconv}
yields a complete equivalence between the global and local conditions.

\begin{example}\label{ex:locconv}
Let $R = M = \mathbb{Z}$, $N = 6\mathbb{Z}$, and $S = \langle 3\rangle$.
One has $(N :_R M) = 6\mathbb{Z}$, and since $6 \nmid 3^n$ for all $n \geq 0$,
the disjointness hypothesis $(N :_R M) \cap S = \emptyset$ holds.

To verify condition~\eqref{eq:stabcond} with $s = 3$, note that for $n = 0$ one
has $(N :_M 1) = 6\mathbb{Z}$, while for $n \geq 1$,
$(N :_M 3^n) = \{m \in \mathbb{Z} : 3^nm \in 6\mathbb{Z}\} = 2\mathbb{Z}$
(since $\gcd(3,2) = 1$). Thus $(N :_M 3^n) = 2\mathbb{Z} = (N :_M 3)$ for all
$n \geq 1$, and $(N :_M 1) = 6\mathbb{Z} \subseteq 2\mathbb{Z} = (N :_M 3)$,
confirming~\eqref{eq:stabcond} for every $s' \in S$.

By Theorem~\ref{thm:locconv}, $N = 6\mathbb{Z}$ is $S$-sdfa-primary if and only
if $S^{-1}(6\mathbb{Z})$ is sdfa-primary in $S^{-1}\mathbb{Z} = \mathbb{Z}[1/3]$.
Since $3$ becomes a unit in $\mathbb{Z}[1/3]$, one has
$6\mathbb{Z}[1/3] = 2\mathbb{Z}[1/3]$. As $2$ remains prime in $\mathbb{Z}[1/3]$,
the ideal $2\mathbb{Z}[1/3]$ is prime and hence sdfa-primary, confirming that
$6\mathbb{Z}$ is $S$-sdfa-primary.
\end{example}

Theorem~\ref{thm:localization} concerns localization at $S$ itself. The following
proposition extends this to localization at a prime ideal $\mathfrak{p}$ disjoint
from $S$; the hypothesis $(N :_R M) \cap (R \setminus \mathfrak{p}) = \emptyset$
ensures, for finitely generated $M$, that the localized submodule remains proper. As usual,
$R_\mathfrak{p} = (R \setminus \mathfrak{p})^{-1}R$ denotes the localization of
$R$ at $\mathfrak{p}$, and we write $N_\mathfrak{p} = (R \setminus \mathfrak{p})^{-1}N$
and $M_\mathfrak{p} = (R \setminus \mathfrak{p})^{-1}M$ for the corresponding
localizations of $N$ and $M$.

\begin{proposition}\label{prop:primelocal}
Let $S \subset R$ be a multiplicatively closed subset, $M$ a finitely generated
$R$-module, $\mathfrak{p}$ a prime ideal of $R$ with $S \cap \mathfrak{p} = \emptyset$, and
$N$ a proper submodule of $M$ with $(N :_R M) \cap (R \setminus \mathfrak{p}) = \emptyset$.
If $N$ is $S$-sdfa-primary, then $(R \setminus \mathfrak{p})^{-1}N$ is an
sdfa-primary submodule of the $R_\mathfrak{p}$-module $(R \setminus \mathfrak{p})^{-1}M$.
\end{proposition}

\begin{proof}
We set $T = R \setminus \mathfrak{p}$; it is multiplicatively closed because
$\mathfrak{p}$ is prime, and $S \subseteq T$ because $S \cap \mathfrak{p} = \emptyset$.
Suppose for contradiction that $T^{-1}N = T^{-1}M$. The localization formula
$(N_\mathfrak{p} :_{R_\mathfrak{p}} M_\mathfrak{p}) = T^{-1}(N :_R M)$ is valid
because $M$ is finitely generated and it implies that $\frac{1}{1}$ lies in
$T^{-1}(N :_R M)$, so there exist an $r \in (N :_R M)$
and elements $u_0, v_0 \in T$ with $v_0 r = v_0 u_0$. Since $r \in (N :_R M)$ we have
$v_0 r \in (N :_R M)$, and since $\mathfrak{p}$ is prime and
$v_0, u_0 \notin \mathfrak{p}$, the product $v_0 u_0 = v_0 r$ belongs to
$R \setminus \mathfrak{p}$. This contradicts
$(N :_R M) \cap (R \setminus \mathfrak{p}) = \emptyset$, so
$T^{-1}N \subsetneq T^{-1}M$.

For the sdfa-primary condition, note that $S \subseteq T$, so an associated
element $s$ of $N$ lies in $T$. Lemma~\ref{lem:loccond}, applied to $T$ and $s$,
gives the sdfa-primary condition for $T^{-1}N$ in $T^{-1}M$. Together with the
properness shown above, $T^{-1}N$ is sdfa-primary.
\end{proof}

The next theorem collects three further consequences of these arguments.

\begin{theorem}\label{thm:maxjac}
Let $S \subset R$ be a multiplicatively closed subset, $M$ an $R$-module, and
$N$ a proper submodule of $M$ with $(N :_R M) \cap S = \emptyset$. In \textup{(a)}
and \textup{(b)} we assume in addition that $M$ is finitely generated.
\begin{enumerate}[label=\textup{(\alph*)}]
  \item If $N$ is $S$-sdfa-primary with associated element $s$ and $\mathfrak{m}$
        is a maximal ideal of $R$ with $s \notin \mathfrak{m}$ and
        $(N :_R M) \cap (R \setminus \mathfrak{m}) = \emptyset$, then
        $N_\mathfrak{m}$ is sdfa-primary in $M_\mathfrak{m}$.
  \item If $N$ is $S$-sdfa-primary, then $N_\mathfrak{p}$ is sdfa-primary in
        $M_\mathfrak{p}$ for every prime ideal $\mathfrak{p}$ of $R$ with
        $S \cap \mathfrak{p} = \emptyset$ and
        $(N :_R M) \cap (R \setminus \mathfrak{p}) = \emptyset$.
  \item If $(N :_R M) \subseteq \Jac(R)$ and $N$ is sdfa-primary, then $N$ is
        $(R \setminus \mathfrak{m})$-sdfa-primary for every maximal ideal
        $\mathfrak{m}$ of $R$.
\end{enumerate}
\end{theorem}

\begin{proof}
We begin with part~(a). The properness of $N_\mathfrak{m}$ follows by the same
argument as in Proposition~\ref{prop:primelocal}, with $\mathfrak{m}$ in place
of $\mathfrak{p}$.

For the sdfa-primary condition, set $T = R \setminus \mathfrak{m}$, which is
multiplicatively closed because $\mathfrak{m}$ is prime. Since $s \notin \mathfrak{m}$,
we have $s \in T$, and Lemma~\ref{lem:loccond}, applied to $T$ and $s$, shows that
$N_\mathfrak{m} = T^{-1}N$ satisfies the sdfa-primary condition in
$M_\mathfrak{m} = T^{-1}M$. Together with the properness shown above,
$N_\mathfrak{m}$ is sdfa-primary in $M_\mathfrak{m}$.

The conclusion of part~(b) is a direct consequence of
Proposition~\ref{prop:primelocal}, whose hypotheses are satisfied here.

For part~(c), since $(N :_R M) \subseteq \Jac(R) \subseteq \mathfrak{m}$
for every maximal ideal $\mathfrak{m}$, we have
$(N :_R M) \cap (R \setminus \mathfrak{m}) = \emptyset$. Together with the
assumption that $N$ is sdfa-primary, Proposition~\ref{prop:basic}(a) with
$T = R \setminus \mathfrak{m}$ yields that $N$ is
$(R \setminus \mathfrak{m})$-sdfa-primary.
\end{proof}

\begin{remark}
The hypothesis $(N :_R M) \subseteq \Jac(R)$ in part~(c) is the natural global
condition ensuring that $(N :_R M) \subseteq \mathfrak{m}$ for all maximal ideals
simultaneously, which is the disjointness hypothesis needed at each $\mathfrak{m}$.

Parts~(a) and~(b) are related as follows. In part~(a) only the associated
element $s$ is required to avoid $\mathfrak{m}$, whereas part~(b) requires
$S \cap \mathfrak{p} = \emptyset$. The proof of
Proposition~\ref{prop:primelocal} shows that only $s \notin \mathfrak{p}$ is used
there as well, so (b) also holds under that weaker assumption; part~(a) is then
the case $\mathfrak{p} = \mathfrak{m}$, and it applies in situations where other
elements of $S$ may lie in $\mathfrak{m}$.
\end{remark}

We turn to the behavior of the $S$-sdfa-primary property under ring-theoretic
extensions. In each of the three constructions below, the $S$-sdfa-primary
condition on an ideal $\mathfrak{a}$ of $R$ is shown to be equivalent to the
corresponding condition on the image ideal in the extended ring. The proofs share
a common mechanism: the first component of any element in the extended ring lies
in $R$, and the ideal structure of the extension absorbs all terms arising from
the second component.

\subsection{Amalgamated algebras}
In the following we study the behaviour of \emph{amalgamated algebras
along a ring homomorphism} with respect to the $S$-sdfa-primary condition. This type of structure was introduced by D'Anna, Finocchiaro, and
Fontana~\cite{DAnnafontana2009, DAnnafontana2010}. Let $f \colon R \to R'$ be a
ring homomorphism and $J \subseteq R'$ an ideal. The amalgamated algebra is
\[
R \bowtie^f J = \{(r,\, f(r) + j) : r \in R,\, j \in J\} \subseteq R \times R',
\]
with componentwise operations. For a multiplicatively closed subset $S \subset R$
and a proper ideal $\mathfrak{a} \subseteq R$ with $\mathfrak{a} \cap S = \emptyset$, define
\[
\mathfrak{a}^f_J = \{(r,\, f(r)+j) \in R \bowtie^f J : r \in \mathfrak{a},\, j \in J\} \quad\text{ and }\quad
S^f = \{(s,\, f(s)) : s \in S\}.
\]
That $\mathfrak{a}^f_J$ is an ideal of $R \bowtie^f J$ is immediate from the
ring homomorphism property of $f$ and the fact that $J$ is an $R'$-ideal.

This construction contains the amalgamated duplication: setting $f = \mathrm{id}$ and
$J = I$ recovers it and we will state the corresponding result in Theorem \ref{thm:duplication}. The isomorphism $R \bowtie^f J \cong R(+)J$ that 
holds whenever $J^2 = 0$ yields a result for idealizations. We will state the general 
result about idealizations as Theorem \ref{thm:idealization}. The following theorem
establishes the transfer result in full generality, with the same
first-component extraction strategy at its core.

\begin{theorem}\label{thm:amalgalgebra}
Let $R$ be a commutative ring with identity, $S$ a multiplicatively closed subset
of $R$, $f \colon R \to R'$ a ring homomorphism, $J \subseteq R'$ an ideal, and
$\mathfrak{a}$ a proper ideal of $R$ with $\mathfrak{p} \cap S = \emptyset$. Then $\mathfrak{a}$ is $S$-sdfa-primary in $R$
if and only if $\mathfrak{a}^f_J$ is $S^f$-sdfa-primary in $R \bowtie^f J$.
\end{theorem}

\begin{proof}
Since $1 \notin \mathfrak{a}$, the element $(1, f(1))$ belongs to $R \bowtie^f J$
but not to $\mathfrak{a}^f_J$, confirming that the latter is proper. For the
disjointness condition, any element of the colon ideal
$(\mathfrak{a}^f_J :_{R \bowtie^f J} R \bowtie^f J)$ must satisfy
$(r, f(r)+j) \cdot (1, f(1)) = (r, f(r)+j) \in \mathfrak{a}^f_J$,
which ensures $r \in \mathfrak{a}$. Since every
$(s, f(s)) \in S^f$ has $s \notin \mathfrak{a}$, the intersection with $S^f$
is empty.

Assume $\mathfrak{a}$ is $S$-sdfa-primary, and let $s \in S$ be an associated element; write
$\hat{s} = (s, f(s)) \in S^f$. Suppose $(\alpha_1^2 - \alpha_2^2)\beta \in
\mathfrak{a}^f_J$ with $\alpha_i = (a_i, f(a_i) + j_i)$ and
$\beta = (x, f(x)+\ell)$, where $j_1, j_2, \ell \in J$.

By componentwise multiplication, $\alpha_i^2 = (a_i^2,\, f(a_i^2) + j_i')$ for
some $j_i' \in J$, since $f(a_i)^2 = f(a_i^2)$ and the remaining terms
$2f(a_i)j_i$ and $j_i^2$ both lie in $J$. The first component of
$(\alpha_1^2 - \alpha_2^2)\beta$ is therefore $(a_1^2 - a_2^2)x$, which lies in
$\mathfrak{a}$. The $S$-sdfa-primary condition gives $s(a_1-a_2)x \in \mathfrak{a}$
or $s(a_1+a_2)^k x \in \mathfrak{a}$ for some $k \geq 1$.

Suppose $s(a_1-a_2)x \in \mathfrak{a}$. Since
$\alpha_1 - \alpha_2 = (a_1-a_2,\, f(a_1-a_2)+(j_1-j_2))$, the second
component of $\hat{s}(\alpha_1-\alpha_2)\beta$ expands as
\begin{align*}
f(s) \cdot f(a_1-a_2) \cdot f(x) &= f(s(a_1-a_2)x), \\
f(s) \cdot f(a_1-a_2) \cdot \ell &\in J, \\
f(s) \cdot (j_1-j_2) \cdot f(x) &\in J, \\
f(s) \cdot (j_1-j_2) \cdot \ell &\in J.
\end{align*}
Thus the second component equals $f(s(a_1-a_2)x) + j'$ for some $j' \in J$,
and since $s(a_1-a_2)x \in \mathfrak{a}$, the element $\hat{s}(\alpha_1-\alpha_2)\beta$ 
belongs to $\mathfrak{a}^f_J$.

Now suppose $s(a_1+a_2)^k x \in \mathfrak{a}$. The second entry of
$\alpha_1 + \alpha_2$ is $f(a_1+a_2) + (j_1+j_2)$, so by the binomial theorem
the second entry of $(\alpha_1+\alpha_2)^k$ equals $f((a_1+a_2)^k) + j_0$
for some $j_0 \in J$. Expanding the second component of
$\hat{s}(\alpha_1+\alpha_2)^k\beta$ gives
\begin{align*}
f(s) \cdot f((a_1+a_2)^k) \cdot f(x) &= f(s(a_1+a_2)^k x), \\
f(s) \cdot f((a_1+a_2)^k) \cdot \ell &\in J, \\
f(s) \cdot j_0 \cdot f(x) &\in J, \\
f(s) \cdot j_0 \cdot \ell &\in J.
\end{align*}
Thus the second component equals $f(s(a_1+a_2)^k x) + j''$ for some $j'' \in J$,
and the element $\hat{s}(\alpha_1+\alpha_2)^k\beta$ lies in $\mathfrak{a}^f_J$.

For the converse, suppose $\mathfrak{a}^f_J$ is $S^f$-sdfa-primary,
and let $(s, f(s)) \in S^f$ be an associated element.
Given $a_1, a_2, x \in R$ with $(a_1^2-a_2^2)x \in \mathfrak{a}$, set
$\alpha_i = (a_i, f(a_i))$ and $\beta = (x, f(x))$. Then $(\alpha_1^2-\alpha_2^2)\beta =
((a_1^2-a_2^2)x,\, f((a_1^2-a_2^2)x))$ lies in $\mathfrak{a}^f_J$.
The $S^f$-sdfa-primary condition gives $\hat{s}(\alpha_1-\alpha_2)\beta \in
\mathfrak{a}^f_J$ or $\hat{s}(\alpha_1+\alpha_2)^k\beta \in \mathfrak{a}^f_J$.
In either case the first component is $s(a_1-a_2)x$ or $s(a_1+a_2)^k x$,
which lies in $\mathfrak{p}$ as required.
\end{proof}

\subsection{Amalgamated duplication} 

Setting $R' = R$, $f = \mathrm{id}_R$, and $J = I$ in Theorem~\ref{thm:amalgalgebra} 
yields a result about the \emph{amalgamated duplication} of $R$ along an ideal $I$, introduced by
D'Anna and Fontana~\cite{DAnnafontana2007}. This is the subring
$R \bowtie I = \{(r, r+i) : r \in R,\, i \in I\}$ of $R \times R$, equipped
with the operations inherited from $R \times R$. Componentwise multiplication
gives $(r_1, r_1+i_1)(r_2, r_2+i_2) = (r_1r_2,\, r_1r_2 + r_1i_2 + r_2i_1 + i_1i_2)$,
which lies in $R \bowtie I$ since $r_1i_2+r_2i_1+i_1i_2 \in I$.
For an ideal $\mathfrak{a}$ of $R$, the set 
$\mathfrak{a} \bowtie I = \{(r, r+i) : r \in \mathfrak{a},\, i \in I\}$
is an ideal of $R \bowtie I$, and we write $S \bowtie 0 = \{(s,s) : s \in S\}$.

In this case  $R \bowtie^{\mathrm{id}} I = R \bowtie I$,
$\mathfrak{a}^{\mathrm{id}}_I = \mathfrak{a} \bowtie I$, and $S^{\mathrm{id}} = S \bowtie 0$. We state the following result explicitly; it is a corollary  of Theorem~\ref{thm:amalgalgebra}.

\begin{theorem}\label{thm:duplication}
Let $R$ be a commutative ring with identity, $I$ an ideal of $R$, $S$ a
multiplicatively closed subset of $R$, and $\mathfrak{a}$ a proper ideal of $R$
with $\mathfrak{a} \cap S = \emptyset$. Then $\mathfrak{a}$ is
$S$-sdfa-primary in $R$ if and only if $\mathfrak{a} \bowtie I$ is
$S \bowtie 0$-sdfa-primary in $R \bowtie I$. \hfill \qed
\end{theorem}

\subsection{Idealization} 
Recall that the \emph{idealization} (or trivial extension or square zero extension) $R(+)M$ of a ring $R$
by an $R$-module $M$ is the set $R \times M$ equipped with addition
$(r_1, m_1) + (r_2, m_2) = (r_1 + r_2, m_1 + m_2)$ and multiplication
$(r_1, m_1)(r_2, m_2) = (r_1 r_2,\, r_1 m_2 + r_2 m_1)$;
see~\cite{AndersonWinders2009} for a systematic treatment.

For an ideal $\mathfrak{a}$ of $R$, the set
$\mathfrak{a}(+)M = \{(r, m) : r \in \mathfrak{a},\, m \in M\}$
is an ideal of $R(+)M$. For a multiplicatively closed subset $S \subset R$ we set
$S(+)0 = \{(s,0) : s \in S\}$ and $S(+)M = \{(s,m) : s \in S,\, m \in M\}$; both are
multiplicatively closed subsets of $R(+)M$.

In what follows, an ideal $\mathfrak{a}$ of $R$ is called
\emph{$S$-sdfa-primary} if it is an $S$-sdfa-primary submodule of the $R$-module $R$;
that is, $\mathfrak{a}$ is proper, $\mathfrak{a} \cap S = \emptyset$, and there is an $s \in S$ such that, for all $a, b, x \in R$, $(a^2-b^2)x \in \mathfrak{a}$ implies 
$s(a-b)x \in \mathfrak{a}$ or $s(a+b)^k x \in \mathfrak{a}$ for some $k \geq 1$.

The following theorem shows that the $S$-sdfa-primary condition on $\mathfrak{a}$
lifts to $\mathfrak{a}(+)M$ regardless of $M$, and that $S(+)0$ may be enlarged
to $S(+)M$ without affecting the conclusion.

\begin{theorem}\label{thm:idealization}
Let $R$ be a commutative ring with identity, $M$ an $R$-module, $S$ a
multiplicatively closed subset of $R$, and $\mathfrak{a}$ a proper ideal of $R$
with $\mathfrak{a} \cap S = \emptyset$.
The following are equivalent.
\begin{enumerate}[label=\textup{(\alph*)}]
  \item $\mathfrak{a}$ is an $S$-sdfa-primary ideal of $R$.
  \item $\mathfrak{a}(+)M$ is $S(+)0$-sdfa-primary in $R(+)M$.
  \item $\mathfrak{a}(+)M$ is $S(+)M$-sdfa-primary in $R(+)M$.
\end{enumerate}
\end{theorem}

\begin{proof}
Since $\mathfrak{a}$ is proper, the ideal $\mathfrak{a}(+)M$ of $R(+)M$ is also proper. Both
$S(+)0$ and $S(+)M$ are multiplicatively closed in $R(+)M$, and we verify 
that $(\mathfrak{a}(+)M :_{R(+)M} R(+)M) = \mathfrak{a}(+)M$: being an element in
the colon ideal requires the first component to lie in $\mathfrak{a}$, and
conversely any element with first component in $\mathfrak{a}$ maps all
of $R(+)M$ into $\mathfrak{a}(+)M$. Since $\mathfrak{a} \cap S = \emptyset$,
both intersections $\mathfrak{a}(+)M \cap (S(+)0)$ and
$\mathfrak{a}(+)M \cap (S(+)M)$ are empty.

Assume $\mathfrak{a}$ is $S$-sdfa-primary, and let $s \in S$ be the associated
element; write $\hat{s} = (s,0) \in S(+)0$. Suppose
$\bigl((a,m_1)^2 - (b,m_2)^2\bigr)(x,n) \in \mathfrak{a}(+)M$.
One computes $(a,m_1)^2 = (a^2, 2am_1)$ and $(b,m_2)^2 = (b^2, 2bm_2)$, so
the first component of $\bigl((a,m_1)^2-(b,m_2)^2\bigr)(x,n)$ is $(a^2-b^2)x$,
which lies in $\mathfrak{a}$.

The $S$-sdfa-primary condition gives $s(a-b)x \in \mathfrak{a}$ or 
$s(a+b)^k x \in \mathfrak{a}$ for some $k \geq 1$. If we have $s(a-b)x \in \mathfrak{a}$, then
$\hat{s}((a,m_1)-(b,m_2))(x,n) = (s(a-b)x,\, s(a-b)n + s(m_1-m_2)x)$,
which belongs to $\mathfrak{a}(+)M$. If instead $s(a+b)^k x \in \mathfrak{a}$,
the first component of $(r,u)^k$ being $r^k$ gives first component 
$s(a+b)^k x \in \mathfrak{a}$ for $\hat{s}((a,m_1)+(b,m_2))^k(x,n)$, so this
element belongs to $\mathfrak{a}(+)M$ as well. This establishes~(b).

That (b) implies (c) follows from
Proposition~\ref{prop:basic}(e) applied to $S_1 = S(+)0 \subseteq S_2 = S(+)M$,
using the disjointness established above. 

Now suppose (c) holds, and let $(s, m_0) \in S(+)M$ be an associated element.
Given $a, b, x \in R$ with $(a^2 - b^2)x \in \mathfrak{a}$, one has
$\bigl((a,0)^2 - (b,0)^2\bigr)(x,0) = ((a^2-b^2)x, 0) \in \mathfrak{a}(+)M$.
The $S(+)M$-sdfa-primary condition yields
$(s,m_0)(a-b,0)(x,0) \in \mathfrak{a}(+)M$ or
$(s,m_0)(a+b,0)^k(x,0) \in \mathfrak{a}(+)M$.
In either case, the first component is $s(a-b)x$ or $s(a+b)^k x$, which lies
in $\mathfrak{a}$ as required.
\end{proof}

\begin{remark}\label{rem:duplication_idealization}

Assume that $f\colon R \to R'$ is any ring homomorphism and that $J$ is an ideal of $R'$ with
$J^2 = 0$. Then $J$ is an $R$-module via $r \cdot j = f(r)j$, and the map
$\psi \colon R \bowtie^f J \to R(+)J$, $\psi(r, f(r)+j) = (r, j)$, is a ring isomorphism.
Indeed, $\psi$ is well defined and bijective because $j$ is determined by $r$ and the
second coordinate. It is visibly additive and it is multiplicative because
$(r_1, f(r_1)+j_1)(r_2, f(r_2)+j_2) = (r_1r_2,\, f(r_1r_2) + f(r_1)j_2 + f(r_2)j_1 + j_1j_2)$
and $j_1 j_2 = 0$. Moreover, $\psi$ maps $\mathfrak{a}^f_J$ to $\mathfrak{a}(+)J$
and $S^f$ to $S(+)0$.

In particular, for an arbitrary $R$-module $M$, set $R' = R(+)M$, $f(r) = (r,0)$,
and $J = 0(+)M$, so that $J^2 = 0$. Then $R \bowtie^f J \cong R(+)M$, and
Theorem~\ref{thm:amalgalgebra} yields the equivalence of \textup{(a)} and 
\textup{(b)} in Theorem~\ref{thm:idealization} for every $M$. Part  
\textup{(c)} of that theorem involves 
the ideal $\mathfrak{a}(+) M$, and this is not of this form, so
it does not follow from Theorem~\ref{thm:amalgalgebra}: 

\medskip 
Without the assumption $J^2 = 0$, the map $\psi$ above is not multiplicative, so it does not yield an isomorphism between the amalgamated algebra $R \bowtie^f J$ and $R (+) J$.

For example, for $R = \mathbb{Z}/6\mathbb{Z}$ and $I = 2R$, the ring $R \bowtie I$ is
reduced, because it is a subring of $R \times R$, whereas for every ring $A$
and every nonzero $A$-module $M$ the ring $A(+)M$ has the nonzero
nilpotent element $(0,m)$. 
Hence $R \bowtie I$ cannot be of the form $A(+)M$ for any ring $A$ and any $A$-module  $M \neq 0$.  

\end{remark}

\section{Conclusion}

This paper has developed a foundational theory of $S$-sdfa-primary submodules of
modules over commutative rings, combining the $S$-modification introduced by Ansari-Toroghy
and Pourmortazavi with the square-difference factor absorbing primary ideal
condition of Khashan, Yetkin \c{C}elikel, and Tekir lifted to the module
setting. The foundational properties established in Section~2---closure and
inheritance, behavior under homomorphisms, equivalent characterizations, and the
product structure theorem---provide a systematic picture of the notion at the
module level. Section~3 complements this by describing how $S$-sdfa-primary
submodules behave under localization, for finitely generated modules (Theorem \ref{thm:localization}) and under a 
colon-stabilization hypothesis for the converse (Theorem \ref{thm:locconv}). We also show how the notion interacts with standard ring-theoretic
constructions, with the amalgamated algebra theorem
(Theorem~\ref{thm:amalgalgebra}) containing the duplication theorem, and the equivalence of the first two
conditions of the idealization theorem, as special cases. Together,
these results lay the groundwork for the structural theory of $S$-sdfa-primary submodules
and open natural directions for further investigation, including decomposition
theory and behavior over specific classes of rings.

\section*{Acknowledgements}
The second author thanks the MIN-Faculty of the University of
Hamburg for its hospitality and both authors thank Yildiz Technical University for the support of this work.

\subsection*{Funding}
The authors received no funding for this work.

\subsection*{Data Availability}
Not applicable. No datasets were generated or analyzed in this study.

\subsection*{Conflict of Interest}
The authors declare that there is no conflict of interest.

\subsection*{AI declaration}
No generative AI or AI-assisted tools were used in preparing this manuscript.



\begin{thebibliography}{99}

\bibitem{AndersonBadawi2024}
D.~F.~Anderson, A.~Badawi, and J.~Coykendall,
\textit{Square-difference factor absorbing ideals of a commutative ring},
Comm.\ Algebra \textbf{52} (2024), no.~4, 1542--1550.

\bibitem{AndersonWinders2009}
D.~D.~Anderson and M.~Winders,
\textit{Idealization of a module},
J.\ Commut.\ Algebra \textbf{1} (2009), no.~1, 3--56.

\bibitem{AnsariToroghy2022}
H.~Ansari-Toroghy and S.~S.~Pourmortazavi,
\textit{On $S$-primary submodules},
Int.\ Electron.\ J.\ Algebra \textbf{31} (2022), 74--89.

\bibitem{AtiyahMacdonald}
M.~F.~Atiyah and I.~G.~Macdonald, \textit{Introduction to Commutative Algebra},
Addison-Wesley, Reading, MA, 1969.

\bibitem{DAnnafontana2007}
M.~D'Anna and M.~Fontana,
\textit{An amalgamated duplication of a ring along an ideal: the basic properties},
J.\ Algebra Appl.\ \textbf{6} (2007), no.~3, 443--459.

\bibitem{DAnnafontana2009}
M.~D'Anna, C.~A.~Finocchiaro, and M.~Fontana,
\textit{Amalgamated algebras along an ideal},
in \textit{Commutative Algebra and its Applications}, M.~Fontana,
S.-E.~Kabbaj, B.~Olberding, and I.~Swanson (eds.), Walter de Gruyter,
Berlin, 2009, pp.~155--172.

\bibitem{DAnnafontana2010}
M.~D'Anna, C.~A.~Finocchiaro, and M.~Fontana,
\textit{Properties of chains of prime ideals in an amalgamated algebra along
an ideal},
J.\ Pure Appl.\ Algebra \textbf{214} (2010), 1633--1641.

\bibitem{DaraniSoheilnia2011}
A.~Y.~Darani and F.~Soheilnia,
\textit{$2$-absorbing and weakly $2$-absorbing submodules},
Thai J.\ Math.\ \textbf{9} (2011), no.~3, 577--584.

\bibitem{DaraniSoheilnia2012}
A.~Y.~Darani and F.~Soheilnia,
\textit{On $n$-absorbing submodules},
Math.\ Commun.\ \textbf{17} (2012), no.~2, 547--557.

\bibitem{EbrahimiAtani2007}
S.~Ebrahimi Atani and F.~Farzalipour,
\textit{On weakly prime submodules},
Tamkang J.\ Math.\ \textbf{38} (2007), no.~3, 247--252.

\bibitem{EbrahimiAtani2005}
S.~Ebrahimi Atani and F.~Farzalipour,
\textit{On weakly primary ideals},
Georgian Math.\ J.\ \textbf{12} (2005), no.~3, 423--429.

\bibitem{Farshadifar2021}
F.~Farshadifar,
\textit{$S$-secondary submodules of a module},
Comm.\ Algebra \textbf{49} (2021), no.~4, 1394--1404.

\bibitem{HamedMalek2020}
A.~Hamed and A.~Malek,
\textit{$S$-prime ideals of a commutative ring},
Beitr.\ Algebra Geom.\ \textbf{61} (2020), no.~3, 533--542.

\bibitem{KhashanCelikelTekir2025}
H.~A.~Khashan, E.~Yetkin \c{C}elikel, and \"{U}.~Tekir,
\textit{Square-difference factor absorbing primary ideals of commutative rings},
J.\ Algebra Appl.\ (2025), doi:10.1142/S0219498827500824.

\bibitem{Lu1984}
C.~P.~Lu,
\textit{Prime submodules of modules},
Comment.\ Math.\ Univ.\ St.\ Pauli \textbf{33} (1984), 61--69.

\bibitem{McCaslandMoore1992}
R.~L.~McCasland and M.~E.~Moore,
\textit{Prime submodules},
Comm.\ Algebra \textbf{20} (1992), no.~6, 1803--1817.

\bibitem{Mirzaei2026}
F.~Mirzaei and R.~Nekooei,
\textit{A characterization of $S$-prime and $S$-primary decomposition of
submodules of a module over a Dedekind domain},
Iran.\ J.\ Sci.\ \textbf{50} (2026), 183--190.

\bibitem{Mostafanasab2016}
H.~Mostafanasab, E.~Yetkin \c{C}elikel, \"{U}.~Tekir, and A.~Y.~Darani,
\textit{On $2$-absorbing primary submodules of modules over commutative rings},
An.\ \c{S}t.\ Univ.\ Ovidius Constan\c{t}a Ser.\ Mat.\ \textbf{24} (2016), no.~1, 335--351.

\bibitem{Sevim2019}
E.~\c{S}.~Sevim, T.~Arabac\i, \"{U}.~Tekir, and S.~Ko\c{c},
\textit{On $S$-prime submodules},
Turkish J.\ Math.\ \textbf{43} (2019), no.~2, 1036--1046.

\bibitem{Smith2001}
P.~F.~Smith,
\textit{Primary modules over commutative rings},
Glasgow Math.\ J.\ \textbf{43} (2001), 103--111.

\end{thebibliography}
\end{document}